\documentclass[11pt]{article}
\usepackage[T1]{fontenc}
\usepackage{lmodern}
\usepackage[letterpaper,margin=1.05in]{geometry}
\usepackage{amsmath,amssymb,amsthm,mathtools}
\usepackage{microtype}
\usepackage[hidelinks]{hyperref}
\hypersetup{pdftitle={Two or Infinitely Many Simple Reeb Orbits in Dimension Three}}

\newtheorem{theorem}{Theorem}[section]
\newtheorem{proposition}[theorem]{Proposition}
\newtheorem{lemma}[theorem]{Lemma}
\newtheorem{corollary}[theorem]{Corollary}
\theoremstyle{definition}

\theoremstyle{remark}

\numberwithin{equation}{section}
\DeclareMathOperator{\Tor}{Tor}
\DeclareMathOperator{\PD}{PD}
\newcommand{\R}{\mathbb R}
\newcommand{\Q}{\mathbb Q}
\newcommand{\Z}{\mathbb Z}
\newcommand{\Horb}{H_{\mathrm{orb}}}

\title{Two or Infinitely Many Simple Reeb Orbits in Dimension Three}
\author{Genghong Lin $^{1, 2}$,\thanks{Partially supported by NSFC(12371162) and Key Research Platforms and Projects for Regular Higher Education Institutions in Guangdong Province (2026ZDZX1001). E-mail: ghlin@gzhu.edu.cn.}
\quad Hui Liu $^{3}$,\thanks{Partially supported by NSFC (12371195). E-mail: huiliu00031514@whu.edu.cn.}\\
$^1$ School of Mathematics and Information Science, Guangzhou University,\\Guangzhou, 510006, Guangdong, China\\
$^2$ Guangzhou Center for Applied Mathematics, Guangzhou University,\\Guangzhou, 510006, Guangdong, China\\
$^3$ School of Mathematics and Statistics, Wuhan University,\\Wuhan 430072, Hubei, China}
\date{}

\begin{document}
\maketitle

\begin{abstract}
We prove that a smooth contact form on a closed connected three-manifold has either two or infinitely many simple Reeb orbits. For a finite full orbit link with at least three components, embedded contact homology on fillings gives two constraints. One relates the periods to the boundary rotation numbers of the exterior. The other confines the homological torsion of finite covers to classes carried by the filling pieces. Together they give a Seifert fibration of the exterior whose fiber slopes agree with the rational boundary returns. It follows that the irrationally elliptic components span all rational orbit classes. Surgery along a basis of this span preserves the orbit count and makes all orbit classes rationally trivial. An ECH consequence then makes the first Chern class torsion, so the known dichotomy for torsion contact forms gives a contradiction.
\end{abstract}


\section{Introduction}

Let $\lambda$ be a smooth contact form on a closed connected three-manifold $Y$. We orient $Y$ by $\lambda\wedge d\lambda$ and $\xi=\ker\lambda$ by $d\lambda|_\xi$. Its Reeb vector field $R_\lambda$ is defined by $\lambda(R_\lambda)=1$ and $\iota_{R_\lambda}d\lambda=0$. The flow of $R_\lambda$ is called the {Reeb flow\/}.
A periodic orbit of the Reeb flow, which we call a { Reeb orbit} for short, is a map $\gamma:\R/T\Z\to Y$ for some $T>0$ such that $\gamma'(t)=R_\lambda(\gamma(t))$. Here $T$ is the period of $\gamma$. We declare two Reeb orbits to be equivalent if they differ by reparametrizing the domain $\R/T\Z$ by a translation. Any Reeb orbit $\gamma$ is a degree $d$ cover of its image for some $d\ge 1$. We refer to the integer $d$ as the { covering multiplicity} of $\gamma$, and we say that $\gamma$ is {simple} when $d=1$, i.e.\ the map $\gamma$ is an embedding. A contact form is nondegenerate when every Reeb orbit has linearized return map with no eigenvalue~$1$. A simple orbit is irrationally elliptic when its linearized return map's eigenvalues are $e^{\pm 2\pi i\rho}$ with $\rho\notin\Q$. Our main result is the following dichotomy about the number of simple Reeb orbits:

\begin{theorem}\label{thm:main}
Let $Y$ be a closed connected three-manifold, let $\lambda$ be a contact form on $Y$, and let $\xi=Ker(\lambda)$ be the associated contact structure, then $\lambda$ has either two or infinitely many simple Reeb orbits. If the first Chern class $c_1(\xi) \in H^2(Y;\mathbb{Z})$ has infinite order, then there are infinitely many simple Reeb orbits.
\end{theorem}

\begin{corollary}\label{cor:lens}
Every smooth contact form on a closed connected three-manifold other than a lens space has infinitely many simple Reeb orbits. Here $S^3$ is included among lens spaces.
\end{corollary}

The corollary follows from Theorem~\ref{thm:main} and the two-orbit classification which also shows that a contact form with exactly two simple orbits is nondegenerate and both orbits are irrationally elliptic \cite[Theorem~1.2 and Corollary~1.3]{CGHHL_two}.

\subsection{History and scope}

The three-dimensional Weinstein conjecture asks for a closed Reeb orbit. Rabinowitz proved periodic-orbit existence on compact regular star-shaped energy levels \cite{Rabinowitz}. Hofer established the conjecture on $S^3$ and for overtwisted contact forms in dimension three \cite{Hofer1993}. Taubes established it on every closed contact three-manifold \cite{Taubes}. Using the ECH volume law \cite[Theorem~1.3]{CGHR}, Cristofaro-Gardiner and Hutchings obtained at least two simple orbits. They also proved that the least periods of a finite full set of simple orbits are not all integer multiples of one positive number \cite[Theorems~1.1 and 1.3]{CGH_two}.

Hofer, Wysocki and Zehnder proved the dichotomy on strictly convex hypersurfaces in $\R^4$ by constructing disk-like global sections \cite{HWZ_convex}. The return map preserves the finite area induced by $d\lambda$. Taking an iterate that fixes an interior periodic point and deleting that point gives an open annulus. If a second interior periodic orbit exists, Franks's theorem gives infinitely many \cite[Theorem~4.4]{Franks}. The finite-energy foliation theorem extended the dichotomy to the tight three-sphere under nondegeneracy and a transversality condition on stable and unstable manifolds of hyperbolic orbits. The general tight-sphere statement was posed in the same work \cite[Corollary~1.10 and Conjecture~1.13]{HWZ_foliations}.

For closed contact three-manifolds, Cristofaro-Gardiner, Hutchings and Pomerleano proved the dichotomy for nondegenerate forms with torsion $c_1(\xi)$. They also obtained at least three simple orbits for possibly degenerate forms with $c_1(\xi)$ of infinite order \cite[Theorems~1.4 and 1.7(a)]{CGHP}. Colin, Dehornoy and Rechtman used broken book decompositions to prove the dichotomy for nondegenerate Reeb vector fields with arbitrary $c_1(\xi)$ and extended it to a $C^1$-open neighborhood of those fields \cite[Theorem~1.2 and Section~4.7]{CDR}. Cristofaro-Gardiner, Hryniewicz, Hutchings and Liu established the dichotomy for all smooth forms with torsion $c_1(\xi)$, settling the star-shaped conjecture in $\R^4$ \cite[Theorem~1.1 and Corollary~1.3]{CGHHL_JAMS}. Now our Theorem~\ref{thm:main} addresses the torsion-removal question in \cite[Section~1.4]{CGHHL_JAMS} and its proof is finally transformed into \cite[Theorem~1.1]{CGHHL_JAMS}. Another proof of the two or infinity dichotomy, which was deduced from the existence of Birkhoff
section for every Reeb flow on a closed three-manifold, can be found in \cite[Corollary 3]{CG}.

\subsection{Proof outline}

The torsion proof uses the comparison of the ECH index $I$ with the curve-topology index $J_0$ to control holomorphic cylinders. The cylinders give annular Birkhoff sections for perturbations, and an evaluation map from a limiting family gives a covering of the complement of a two-component orbit link \cite[Section~1.3 and Lemmas~3.13 and 6.4]{CGHHL_JAMS}. Adding a closed class $A$ to a relative class changes $I-J_0$ by $2\langle c_1(\xi),A\rangle$ \cite[Equations~(2.2) and (2.13)]{CGHHL_JAMS}. We use ECH spectral invariants in fixed integral homology labels on closed fillings and ultimately apply the torsion theorem to a surgered contact form.

Suppose $c_1(\xi)$ has infinite order and there are only finitely many simple orbits, then there are at least three by \cite[Theorem~1.7(a)]{CGHP}. Let $L$ be their union and $E$ its compact exterior. The argument has four steps.
\begin{enumerate}
\item \emph{Classify limits on fillings.} We attach contact caps to the boundary tori of $E$ and smooth the form near the gluing tori. Because $L$ contains every simple orbit, the open exterior contains no closed trajectories. Thus every bounded-period limit must lie in a cap or on a gluing torus. Section~\ref{sec:fillings} identifies the possible periods and winding classes of these limits.
\item \emph{Read two constraints from ECH.} In Section~\ref{sec:spectral}, we vary the filled form so that the limiting actions lie in a fixed discrete set. The ECH volume law then gives a class on $E$ taking the value $T_i$ on the boundary direction $[\ell_i]+\rho_i[m_i]$, where $\ell_i$ and $m_i$ are a longitude and a meridian and $\rho_i$ is the framed rotation number. This pairing will exclude contractible limiting trajectories in a suitable filling and hence prove irreducibility. Separately, Proposition~\ref{prop:marked-torsion} uses spectrality in two labels differing by a torsion class. As both labels are carried by limiting cap and seam loops, their difference is carried there as well.
\item \emph{Identify the orbit classes available for surgery.} Section~\ref{sec:topology} uses the finite-cover constraint to rule out hyperbolic pieces and incompatible Seifert fiber slopes. Once the exterior is Seifert fibered, the period pairing and the incommensurability of the original periods \cite[Theorem~1.3]{CGH_two} show that the irrationally elliptic orbits span all simple orbit classes over~$\Q$.
\item \emph{Reduce to torsion.} Section~\ref{sec:surgery} fills along a basis of the orbit span, replacing each chosen orbit by exactly one new core orbit. The resulting rational orbit span vanishes. Spectrality places the Poincar\'e dual of the rational first Chern class in that span (Corollary~\ref{cor:chern-span}), so the resulting form satisfies the hypotheses of the torsion dichotomy.
\end{enumerate}

\medskip

\subsection{AI disclosure} This work was completed with assistance by ChatGPT6 Astra. Our basic idea is  that applying topological surgery and then reducing the ``two or infinity'' problem to the torsion case established in \cite[Theorem~1.1]{CGHHL_JAMS}. 
The original output by AI has been rewritten by the authors which make the writing more standard.

\subsection{Acknowledgements} We thank Dan Cristofaro-Gardiner, Michael Hutchings, Umberto Hryniewicz for very helpful comments.

\section{Preliminaries}\label{sec:preliminaries}

\subsection{Orbit exteriors and filling slopes}\label{sec:peripheral-data}

Let $L=K_1\cup\cdots\cup K_r$ be a finite link of simple Reeb orbits in $(Y,\lambda)$. The link is \emph{full} if its components are all the simple Reeb orbits. Its compact exterior $E=E_L$ has interior $Y\setminus L$ and one boundary torus $\partial_i E$ for each $K_i$. We realize $\partial_i E$ as the circle bundle of oriented normal rays along $K_i$, as in the blow-up construction of Hryniewicz \cite[Section~3.1]{Hryniewicz}.

Let $T_i$ be the least period of $K_i$ and $i_i\colon\partial_i E\to E$ the inclusion. An oriented framing of the normal bundle $\xi|_{K_i}$ gives the longitude $\ell_i$ in the Reeb direction and the positive meridian $m_i$. The transverse flow over one period gives a path of maps of the circle of normal rays. Lift this path to $\R$, starting at the identity, and denote its endpoint by $\widetilde P_i$. Following Hryniewicz \cite[Definition~2.7 and Remark~2.8]{Hryniewicz}, define the framed rotation number, in turns per period, by
\[
  \rho_i=\lim_{n\to\infty}\frac{\widetilde P_i^{\,n}(x)-x}{n}.
\]
The displacement of any iterate is $1$-periodic with oscillation at most one. Its minimum is superadditive and its maximum is subadditive under iteration, so the limit exists and is independent of $x$. A change of starting point conjugates the return by a lift with bounded displacement. Replacing $\ell_i$ by $\ell_i+j m_i$ changes $\rho_i$ to $\rho_i-j$. Consequently the classes
\[
  r_i^*=[\ell_i]+\rho_i[m_i]\in H_1(\partial_iE;\mathbb R),\qquad
  w_L=\sum_{i=1}^r T_i(i_i)_*[m_i]\in H_1(E;\mathbb R)
\]
are independent of the framing. If $\rho_i=p/q$ in lowest terms with $q>0$, we call $q[\ell_i]+p[m_i]$ the positively oriented periodic ray slope. A periodic ray with windings $(h,j)$ satisfies $\widetilde P_i^{\,h}(x)=x+j$. Iterating this identity gives $j/h=\rho_i$.

A \emph{slope} on a torus is a primitive integral homology class up to sign. Dehn filling along a slope attaches a solid torus by identifying its meridian with that slope. In any integral basis, the distance between slopes is the absolute determinant of their two coordinate vectors. A Seifert fibration has a surface orbifold as its base, and the regular circle fiber on a boundary torus determines its fiber slope \cite[Section~2.1]{Hatcher3M}.

A three-manifold is irreducible if every embedded sphere bounds a ball. A torus is incompressible if its inclusion is injective on $\pi_1$. For a compact orientable irreducible three-manifold with empty or incompressible torus boundary, the JSJ decomposition cuts along incompressible tori into Seifert-fibered and atoroidal pieces. By geometrization the pieces that are not Seifert fibered have complete finite-volume hyperbolic interiors. We use these results in the form given by Aschenbrenner, Friedl and Wilton \cite[Theorems~1.6.1 and 1.7.6]{AFW}. A graph manifold has only Seifert pieces.

\subsection{ECH spectral invariants}\label{sec:spectral-labels}
We now review the background on embedded contact homology (ECH) that we will need.
More details about the basic definitions may be found for example in \cite{HutchingsECH}.

We work over $\mathbb F_2$. An orbit set $\mathcal O=\{(K_j,n_j)\}$ consists of finitely many distinct simple Reeb orbits with positive integral multiplicities. Its class and action are
\[
 [\mathcal O]=\sum_j n_j[K_j]\in H_1(Y;\mathbb Z),
 \qquad \mathcal A_\lambda(\mathcal O)=\sum_j n_jT_j.
\]
For a nondegenerate form, the chain generators of embedded contact homology in the integral label $\Gamma\in H_1(Y;\Z)$ are the orbit sets of class $\Gamma$ with hyperbolic multiplicities one \cite[Section~2.1]{CGHHL_two}. Write $\operatorname{ECH}(Y,\xi,\Gamma)$ for the unfiltered group and $\PD$ for Poincar\'e duality. The plane field $\xi$ induces a $\operatorname{Spin}^c$ structure $\mathfrak s_\xi$. The corresponding structure in label $\Gamma$ is $\mathfrak s_\xi+\PD(\Gamma)$. By Cristofaro-Gardiner, Hutchings and Pomerleano \cite[Equation~(2-10)]{CGHP}, its determinant Chern class is
\[
 c_1(\xi)+2\PD(\Gamma).
\]
Every oriented three-manifold is parallelizable \cite[Theorem~3.10]{Geiges}. The splitting $TY=\xi\oplus\R R_\lambda$ gives $c_1(\xi)\bmod 2=w_2(TY)=0$, so the coefficient exact sequence yields $c_1(\xi)=2b$ for some $b\in H^2(Y;\Z)$. Thus $\Gamma_0=-\PD^{-1}(b)$ has zero determinant Chern class, and the labels with torsion determinant Chern class are exactly
\[
 \Gamma_0+\operatorname{Tor}H_1(Y;\mathbb Z).
\]
In such a label the absolute plane-field grading gives an affine $\Z$-grading \cite[Section~3.1 and Theorem~3.1]{HutchingsIndex}. For connected $Y$, the ECH point-constraint map $U$ has degree $-2$, and there is a $U$-sequence of nonzero homogeneous classes $\sigma_k$ with $U\sigma_{k+1}=\sigma_k$ \cite[Section~2.3 and Proposition~2.16]{CGHHL_two}. After choosing a grading origin, their degrees have the form $I_0+2k$.

For $0\ne\sigma\in\operatorname{ECH}(Y,\xi,\Gamma)$, the spectral invariant $c_\sigma(\lambda)$ is the infimum of the action cutoffs at which $\sigma$ is represented in filtered ECH \cite[Definition~2.17]{CGHHL_two}. Nondegenerate conformal perturbations are available by Albers, Bramham and Wendl \cite[Theorem~A.1]{ABW}. Cristofaro-Gardiner and Hutchings \cite[Section~2.5]{CGH_two} extend the invariants continuously to smooth degenerate forms. For positive functions $f_1,f_2$, scaling and monotonicity give
\begin{equation}\label{eq:conformal-comparison}
 e^{-\delta}c_\sigma(f_1\lambda)\le c_\sigma(f_2\lambda)
 \le e^\delta c_\sigma(f_1\lambda),\qquad
 \delta=\|\log(f_2/f_1)\|_\infty .
\end{equation}
Indeed, $e^{-\delta}f_1\le f_2\le e^\delta f_1$. The monotonicity maps come from exact cobordisms between ordered graphs in the symplectization, with canonical unfiltered identifications as in Hutchings and Taubes \cite[Equation~(11), Theorem~1.9 and Remark~1.10]{HT_chord}. For these product cobordisms the maps preserve the integral label and, by Ramos \cite[Lemma~4.1]{Ramos}, the absolute plane-field grading. By Gray stability, the endpoints of a smooth path of contact structures are related by a diffeomorphism isotopic to the identity \cite[Theorem~2.20]{Geiges}. The resulting pullback comparison keeps the integral label and the homotopy class of the grading plane field fixed.

Spectrality applies to smooth forms, including degenerate ones. By Cristofaro-Gardiner, Hryniewicz, Hutchings and Liu \cite[Proposition~2.18(a)]{CGHHL_two}, each nonzero class $\sigma$ admits an orbit set $\mathcal O$ with
\begin{equation}\label{eq:spectrality}
  [\mathcal O]=\Gamma\text{ in }H_1(Y;\mathbb Z),\qquad
  \mathcal A_\lambda(\mathcal O)=c_\sigma(\lambda).
\end{equation}
The integral equality will be used to detect torsion in Section~\ref{sec:topology}. The ECH volume law of Cristofaro-Gardiner, Hutchings and Ramos \cite[Theorem~1.3]{CGHR} concerns a fixed label with torsion determinant Chern class. If $\sigma_k$ are nonzero homogeneous classes in that label with degrees $d_k\to+\infty$, then, for any smooth contact form~$\lambda$,
\begin{equation}\label{eq:ech-volume-law}
 \lim_{k\to\infty}\frac{c_{\sigma_k}(\lambda)^2}{d_k}
 =\int_Y\lambda\wedge d\lambda.
\end{equation}
Changing the grading origin shifts every $d_k$ by a constant and leaves the limit unchanged.

\begin{corollary}\label{cor:chern-span}
Let $H_{\mathrm{orb}}(Y,\lambda)$ be the rational span of the simple Reeb-orbit classes in $H_1(Y;\mathbb Q)$. Then
\[
 \operatorname{PD}^{-1}\bigl(c_1(\ker\lambda)_{\mathbb Q}\bigr)
 \in H_{\mathrm{orb}}(Y,\lambda).
\]
\end{corollary}

\begin{proof}
Apply \eqref{eq:spectrality} to a nonzero class in the label $\Gamma_0$. The resulting orbit set represents $\Gamma_0$, and $\operatorname{PD}^{-1}c_1(\ker\lambda)=-2\Gamma_0$.
\end{proof}

\section{Contact fillings and trajectory limits}\label{sec:fillings}

To apply the closed-manifold ECH results to an orbit exterior, we attach contact caps to the boundary tori of Section~\ref{sec:peripheral-data}. We use squared normal distance for the radial coordinate. Lemma~\ref{lem:trajectory-limits} determines the winding and action of bounded-period limits at the gluing tori, and Corollary~\ref{lem:orbitset-limits} records the consequence for integral homology in finite covers.

\subsection{Local coordinates near the orbit link}\label{sec:boundary-coordinates}

\paragraph{The contact form in a moving frame.}
Fix one component and omit its index. Use the longitudinal coordinate $t\in\mathbb R/\mathbb Z$ with speed $1/T$ on $K$. The contact neighborhood theorem for a transverse knot gives the reference form $dt+\beta$ in the chosen framing \cite[Theorem~2.32 and Example~2.33]{Geiges}. Thus the actual form has the expression
\[
  \lambda=H_+(t,z)(dt+\beta),\qquad
  \beta=\tfrac12(x\,dy-y\,dx),\qquad
  H_+(t,0)=T,\quad d_zH_+(t,0)=0.
\]
The value $H_+(t,0)=T$ follows from $\lambda(R_\lambda)=1$, and $d_zH_+(t,0)=0$ from $\iota_{R_\lambda}d\lambda=0$. Let $M(t)$ be the transverse symplectic flow in this frame, normalized by $M(0)=I$. It satisfies $M(t+1)=M(t)P$, where $P=M(1)$. We may use $t$ as time near the core since $\dot t=1/T$ there. In the linearized transverse equation the variation of this time change multiplies the transverse velocity on the core, which is zero. Thus $M(t)$ also solves the linearized equation with $t$ as time.

For rational $\rho$, write $P=Ce^A$ in a constant symplectic basis, with $C$ orthogonal and commuting with $A$, where  $\rho$ is the framed rotation number for $K$.

\begin{itemize}
\item If $P$ has nonreal eigenvalues, it is conjugate to a rotation of finite order. Take $C=P$ and $A=0$. Use the same choice for $P=\pm I$.
\item For distinct real eigenvalues $\sigma e^{a},\sigma e^{-a}$, take $C=\sigma I$ and $A=\operatorname{diag}(a,-a)$.
\item For a nontrivial Jordan block with real eigenvalue $\sigma$, take $C=\sigma I$ and $A=\sigma P-I$, which has the form $A(x,y)=(ay,0)$.
\end{itemize}
Here $\sigma\in\{1,-1\}$. The change $z=S(t)w$ with $S(t)=M(t)e^{-tA}$ gives the autonomous linearized equation $dw/dt=Aw$. Since $S(t+1)=S(t)C$, the disk coordinates are identified by $(t,w)\sim(t+1,C^{-1}w)$.

The lifted angular map of $S(1)=C$ is translation by $\rho$. For $A=0$ this follows since $P$ is a rotation. For $A\ne0$, the path $e^{-tA}$ leaves an eigenray fixed, so the displacement on this ray agrees with that of the original return lift. The lift commutes with half-turn translation, as it comes from a linear flow. On the eigenray it then has the same displacement at every iterate. The displacement is $\rho$, integral for $C=I$ and half-integral for $C=-I$, so $q\le2$. If $\psi$ is the angle of $w$, the angular lattice is generated by $(1,-\rho)$ and $(0,1)$. The angle $\theta=\psi+\rho t$ gives periodic torus coordinates $(t,\theta)$. In these coordinates the lifted angular map to the original framing is $\theta$ plus a function periodic in both variables. Hence its action on longitude and meridian is the identity. A constant ray of $dw/dt=Aw$ closes in the quotient after $q$ turns and realizes the periodic ray slope.

For irrational $\rho$, a real eigenline is impossible because it gives a periodic oriented ray. The orbit is irrationally elliptic and $P$ is symplectically conjugate to $\operatorname{Rot}_\rho$, rotation by $\rho$ turns. Now $S(t)=M(t)\operatorname{Rot}_{-\rho t}$ is periodic. The lift $\rho$ makes its winding zero, so the angle $\theta$ in this frame gives the original peripheral classes. The linearized transverse equation is again $dw/dt=Aw$, with $A=2\pi\rho J$ and $J(x,y)=(-y,x)$.

The moving frame adds the quadratic term $Q_t(w)dt$ to the pullback of $\beta$, where $Q_t(w)=\tfrac12\det(S(t)w,S'(t)w)$. A radial substitution $w=k\widehat w$, with $k=(1-Q_t(\widehat w))^{-1/2}$, restores the reference form up to a positive factor. Indeed $\beta(k\widehat w)=k^2\beta(\widehat w)$ and $1+Q_t(k\widehat w)=k^2$. The substitution respects the identification since $Q_{t+1}(C^{-1}w)=Q_t(w)$, and is tangent to the identity on the core. Relabel $\widehat w$ as $w$. Pairing $\iota_{R_\lambda}d\lambda=0$ with a transverse vector $W$ and retaining first-order terms gives the following identities for the quadratic part $H_2$ of $H_+$:
\[
  d_wH_2(t,w)(W)=T\det(Aw,W),\qquad
  H_2(t,w)=\tfrac T2\det(Aw,w).
\]
Set $u=\pi|w|^2$ and let $\phi=\psi$ at a rational return and $\phi=\theta$ at an irrational return. We obtain
\begin{equation}\label{eq:exterior-collar}
  \lambda=H_+(dt+u\,d\phi),\qquad
  H_+=T+uB(\phi)+O(u^{3/2}),\qquad
  \partial_u H_+=B(\phi)+O(\sqrt u).
\end{equation}
The bounds are uniform in the angles. Angular differentiation preserves the order of the remainder, by Taylor's theorem in $w$ and the identity $\partial_\phi w=2\pi Jw$. In the rational case with $A=0$ we have $B=0$. For the diagonal and nilpotent real normal forms, respectively, $B(\psi)$ is a nonzero multiple of $\sin(4\pi\psi)$ or $\sin^2(2\pi\psi)$, so successive zeros are at most half a turn apart. At an irrational return, $B=-T\rho$.

The coordinate $u$ defines the smooth collar of the ray torus at $u=0$. It makes the reference form $dt+u\,d\phi$ contact up to the boundary, since its volume form is $dt\wedge du\wedge d\phi$. The collar is diffeomorphic to one in the compact exterior of a tube of small positive radius. In disk radius use the map $u\mapsto\sqrt{(u+u_0\chi(u))/\pi}$, where $u_0>0$ is small and $\chi$ is a smooth cutoff equal to one near zero and zero near the outer edge. This map has positive derivative and leaves the peripheral angles unchanged.

\subsection{Caps and smoothing}\label{sec:cap-models}

Each cap uses the side $u<0$ of the ray torus. On the signed collar the contact form is a positive multiple of $\mu_0=dt+u\,d\phi$. We choose the cap multiplier $H_-$ to equal $T$ at the seam $u=0$, matching the exterior value. Surface caps have periodic fiber flow. Solid-torus caps have a distinguished core orbit and a prescribed constant slope on their concentric tori.

\paragraph{Surface caps.}
Use a rational cap advance $\rho'=p/q$ in lowest terms, with $q>0$. At a rational return take $\rho'=\rho$ and $H_-=T$ in $(t,\psi)$. At an irrational return choose $\rho'$ freely and take $H_-=T/(1+\rho'u)$ in $(t,\theta)$. In the periodic angles $(t,\theta)$ these choices give
\[
  H_-\mu_0=T\,dt+T f(u)(d\theta-\rho' dt),
\]
where $f(u)=u$ or $f(u)=u/(1+\rho'u)$, respectively, and $f'(u)>0$ near $u=0$. The differential annihilates $\partial_t+\rho'\partial_\theta$, so this is the Reeb direction. To extend that direction as a circle fibration, take $\Sigma_{1,1}\times S^1$, where $\Sigma_{1,1}$ is a one-holed torus. Send its positively oriented fiber to the primitive class $q[\ell]+p[m]$. Choose a complementary section boundary class $j_\ell[\ell]+j_m[m]$ with $qj_m-pj_\ell=1$. The cap angles $s$ along the fiber and $\vartheta$ along the section boundary satisfy
\[
  dt=q\,ds+j_\ell\,d\vartheta,\qquad
  d\theta-\rho' dt=q^{-1}d\vartheta.
\]
The collar form is now $Tq\,ds+\beta_\partial$ with
$\beta_\partial=T(j_\ell+q^{-1}f(u))d\vartheta$. The derivative $d\beta_\partial$ orients the base by $du\wedge d\vartheta$, and the opposite outward normals induce opposite seam orientations. To extend $\beta_\partial$ with positive derivative, Stokes's theorem requires positive boundary integral. Adding a multiple of the fiber to the complementary class changes $j_\ell$ by a multiple of $q$, so we can arrange $j_\ell>0$ and $\int_{\partial\Sigma_{1,1}}\beta_\partial=Tj_\ell$. Take a positive area form $\Omega$ agreeing with $d\beta_\partial$ on a thin collar, with total area $Tj_\ell$. This is possible by first making the collar contribution small and then adjusting the interior area by a bump. If $\widetilde\beta$ is any extension of $\beta_\partial$, then $\Omega-d\widetilde\beta$ has compact support in the interior and integral zero. Integration is an isomorphism on top-degree compactly supported de Rham cohomology \cite[Section~5]{BottTu}, so adding a compactly supported primitive gives an extension $\beta_{\rm cap}$ with $d\beta_{\rm cap}=\Omega$. The contact form $Tq\,ds+\beta_{\rm cap}$ has Reeb field $(Tq)^{-1}\partial_s$. Every simple orbit in the interior is a fiber of period $Tq$.

\paragraph{Solid-torus caps.}
We use a constant-slope solid-torus model, as in the contact Dehn surgery construction of \cite[Sections~2.1--2.2]{EtnyreGhrist}. Fix a primitive meridian $b[\ell]+d[m]$ with $b>0$ and $\kappa=d-b\rho>0$. On the punctured solid torus set
\begin{equation}\label{eq:solid-cap}
  \alpha_{\rm cap}=T\,dt+v\nu,\qquad \nu=d\theta-\rho\,dt,\qquad
  -Tb/\kappa<v\le0.
\end{equation}
The boundary $v=0$ is the seam. The radial change $v=Tu$ at a rational return and $v=Tu/(1+\rho u)$ at an irrational return gives $H_-=T$ in the twisted rational frame and $H_-=T/(1+\rho u)$ in the elliptic frame. The evaluation of the cap form on the proposed meridian is $Tb+\kappa v$, which vanishes at $v=-Tb/\kappa$. This is where the meridian circle collapses. Choose integers $a,c$ with $ad-bc=1$. For cap longitude $s$ and meridian angle $\vartheta$, set $t=as+b\vartheta$, $\theta=cs+d\vartheta$ and $v=-Tb/\kappa+r^2$. The form becomes
\[
  \alpha_{\rm cap}=(T/\kappa+(c-\rho a)r^2)\,ds+\kappa r^2\,d\vartheta.
\]
Since $r^2d\vartheta=(x\,dy-y\,dx)/(2\pi)$, the form extends smoothly and its volume form is $(T/\pi)\,ds\wedge dx\wedge dy$. On the collar it has volume form $T\,dt\wedge dv\wedge d\theta$ with $dv/du>0$, so the orientations agree. At the core the Reeb field is $(\kappa/T)\partial_s$, giving least period $T/\kappa$. Off the core, $d\alpha_{\rm cap}=dv\wedge\nu$ and $\alpha_{\rm cap}(\partial_t+\rho\partial_\theta)=T$, so the Reeb field is $(\partial_t+\rho\partial_\theta)/T$. Hence the torus trajectories all have least period $qT$ when $\rho=p/q$ and are aperiodic for irrational $\rho$. When $(b,d)=(1,Q)$, we may take $(a,c)=(0,-1)$, so the oriented core is freely homotopic in the cap to the boundary class $-[m]$.

\paragraph{Smooth contact forms on the filling.}
Let $X$ be the connected closed manifold obtained by attaching the chosen caps. Rescale each piece near the seams so that its form agrees with $\mu_0$ on a smaller collar. A positive rescaling preserves the contact condition, and the rescaled pieces give a smooth contact form $\mu$ on $X$. The original pieces have the form $H\mu$, where $H=H_\pm$ on the smaller collars. The common seam value $T$ and~\eqref{eq:exterior-collar} make $H$ Lipschitz there.

We smooth only the multiplier. On the collars convolve $H$ in $u$ with a nonnegative smooth kernel $K_\epsilon$ supported in $[-\epsilon,\epsilon]$ and of integral one. A smooth radial cutoff blends the convolution with $H$ away from the seam. The result $G_\epsilon$ is positive and smooth, so $\alpha_\epsilon=G_\epsilon\mu$ has the same kernel as $\mu$. Tangential derivatives of $H$ of arbitrary order are bounded by Taylor expansion in $w$, allowing differentiation under the integral. Radial derivatives fall on the kernel. For the first radial derivative we may instead convolve the bounded weak derivative of $H$ since its values agree at the seam. It follows that $G_\epsilon\to H$ uniformly, $\|G_\epsilon\|_{C^1}\le C$, and convergence is smooth on compact subsets off the seams.

In a smaller collar put $G=G_\epsilon$. For Reeb time denoted by a dot, direct differentiation of $G(dt+u\,d\phi)$ gives
\begin{equation}\label{eq:collar-Reeb}
  \dot t=\frac{G+uG_u}{G^2},\qquad
  \dot u=\frac{G_\phi-uG_t}{G^2},\qquad
  \dot\phi=-\frac{G_u}{G^2}.
\end{equation}
Here $G=T+O(|u|+\epsilon)$, $G_u=O(1)$ and $G_t,G_\phi=O(|u|+\epsilon)$. Thus $\dot t$ has a uniform positive lower bound on a sufficiently small collar. The speeds are uniformly bounded there and the radial speed satisfies $|\dot u|\le C(|u|+\epsilon)$. In particular a bounded-time trajectory passing close to the seam stays close to it.

There is also a uniform positive lower bound on traversal periods. On the compact remainder away from the seams, the smooth nonsingular limit gives finitely many flow boxes in each of which one coordinate increases at a rate bounded below. On the collars use local lifts of $t$. By the uniform speed bound, a trajectory of sufficiently short period would stay in one member of this finite cover. The increasing coordinate prevents it from closing there. This argument works on a fixed finite cover and for positive time changes on the collars with factors uniformly bounded above and away from zero, provided there is a smooth nonsingular limit off the seams.

\subsection{Bounded-period limits}\label{sec:trajectory-limits}

\begin{lemma}\label{lem:trajectory-limits}
Let $\pi\colon M\to X$ be a connected finite cover, possibly the identity. Suppose $\epsilon\to0$ and $Z_\epsilon$ are smooth fields on $M$ converging smoothly on compact subsets off the lifted seams to a nonsingular field $Z$. On the lifted collars assume $Z_\epsilon=f_\epsilon R_{\pi^*\alpha_\epsilon}$ with $f_\epsilon$ bounded above and away from zero. Then any sequence $\gamma_\epsilon$ of closed trajectories of $Z_\epsilon$ of bounded traversal period has a subsequence whose periods converge to $\tau_*>0$ and whose period-one reparametrizations converge uniformly to a nonconstant loop $\gamma_*$. For large indices the loops are freely homotopic in $M$ to $\gamma_*$. A limit disjoint from the seams is a closed trajectory of $Z$ with traversal period $\tau_*$.

If a limit meets a seam, it lies on that seam. Let $(h,j)$ be the longitudinal and meridional windings of the projection of $\gamma_*$ to its ray torus. Then
\begin{equation}\label{eq:seam-action}
  h>0,\qquad \int_{\gamma_\epsilon}\pi^*\alpha_\epsilon\longrightarrow Th.
\end{equation}
At a rational return with $H_-=T$ in the twisted frame, $j=\rho h$ and $q\mid h$. At an irrational return with cap advance $\rho'$ one has $\min(\rho,\rho')\le j/h\le\max(\rho,\rho')$. In particular no closed limit lies on an irrational seam with matching advance $\rho'=\rho$.
\end{lemma}

\begin{proof}
First use compactness of the trajectories with respect to the pullback metric. The period bounds give a subsequence converging to $\tau_*>0$. The speed bound makes the period-one reparametrizations equi-Lipschitz, so Arzel\`a--Ascoli's theorem gives a uniform limit. Near the limit of their initial points, the common increasing coordinate gives a fixed positive displacement on a small initial time interval, which proves that the limit is nonconstant. For large indices join corresponding points by unique short geodesics to obtain a free homotopy in $M$. If the limit is disjoint from the seams, smooth convergence of the fields allows passage to the limit in the trajectory equation. The traversal period in the original time variable is $\tau_*$.

\emph{Limits on a seam.}
Suppose the limit meets a seam. At the corresponding time $\tau_0$ on each approximating loop we have $u(\tau_0)\to0$. In the lifted collar the radial speed bound and Gronwall's inequality give
\[
  |u(\tau)|+\epsilon\le (|u(\tau_0)|+\epsilon)e^{C|\tau-\tau_0|}.
\]
The right side tends uniformly to zero over a full period. A first exit from a fixed smaller collar would contradict the inequality, so the limit lies on the seam. Project and retract the approximating loops to the seam torus. Uniform convergence makes them homotopic there to the projected limit, so they have the same windings $(h,j)$. The increase of the lifted $t$-coordinate during a traversal equals $h$ and is positive. Along the projected approximating loops, the form $\alpha_\epsilon$ differs from $Tdt$ by a one-form whose norm tends uniformly to zero. The length bound gives the action limit $Th$.

\emph{Rational winding.}
Use the lifted longitudinal angle as time on an interval of length $h$, and write $r_\epsilon=\epsilon+\sup |u|\to0$. Positive time changes cancel from the ratio of angular to longitudinal speed in~\eqref{eq:collar-Reeb}. Put $F_\epsilon(u)=\int_{-\infty}^uK_\epsilon(w)\,dw$. This is the fraction of the convolution weight on the exterior side. The cap multiplier is constant at a rational return. Thus~\eqref{eq:exterior-collar} gives $G_u=F_\epsilon(u)B(\psi)+O(\sqrt{r_\epsilon})$, and
\[
  \frac{d\psi}{dt}
    =-F_\epsilon(u(t))B(\psi)/T+O(\sqrt{r_\epsilon}).
\]
The error is uniform since $G+uG_u=T+O(r_\epsilon)$. Follow the autonomous flow of $-B/T$ for time $\int_0^t F_\epsilon(u(\tau))\,d\tau$, starting at the same angle. This solves the equation with the error term deleted. Gronwall's inequality bounds the difference in displacements by $o(1)$ on the fixed interval of length $h$.

In the twisted frame the displacement of the approximating loop is $j-\rho h$, because $\theta=\psi+\rho t$. This belongs to $q^{-1}\mathbb Z$. For $B=0$ the autonomous displacement vanishes, so discreteness gives $j-\rho h=0$. For $B\ne0$ we have $q\le2$, and each interval between adjacent zeros has length at most $1/2$. An autonomous trajectory there moves toward an endpoint. Since the speed is bounded by $L_B$ times the distance to that endpoint, where $L_B=\|B'\|_\infty/T$, the distance stays at least $e^{-L_Bh}$ times its initial value during time at most $h$. Thus the autonomous displacement has absolute value at most $(1-e^{-L_Bh})/2<1/2$, uniformly in the starting angle. Since the smallest nonzero lattice displacement has magnitude $1/q\ge1/2$, we again get $j-\rho h=0$. Coprimality gives $q\mid h$.

\emph{Irrational winding.}
The one-sided radial derivatives at the seam are $-T\rho$ and $-T\rho'$. Smoothing gives their convex combination with weights $F_\epsilon(u)$ and $1-F_\epsilon(u)$, up to $O(\sqrt{r_\epsilon})$. The speed ratio $d\theta/dt=-G_u/(G+uG_u)$ is therefore a convex combination of $\rho,\rho'$ up to an error tending uniformly to zero. Its integral over the interval of length $h$ is $j$, giving the claimed bound on $j/h$ in the limit. A matching irrational advance would force the rational number $j/h$ to equal $\rho$.
\end{proof}

\begin{corollary}\label{lem:orbitset-limits}
Under the cover and convergence hypotheses of Lemma~\ref{lem:trajectory-limits}, suppose $Z_\epsilon$ is the Reeb field of a smooth contact form $\beta_\epsilon$. A sequence of $\beta_\epsilon$-orbit sets of bounded action admits a subsequence with fixed multiplicities $m_a$ and limit loops $\gamma_a^*$ for its simple constituents as described in the lemma. Their integral orbit-set classes along the subsequence equal $\sum_a m_a[\gamma_a^*]$ for all sufficiently large indices.
\end{corollary}

\begin{proof}
Each simple constituent contributes its period times its multiplicity to the action. The common positive lower bound on periods therefore bounds the total multiplicity. Pass to a subsequence with a fixed multiplicity list and apply the lemma to each constituent. The free homotopy is on the covering space, so the resulting equality in $H_1(M;\mathbb Z)$ holds for each constituent before multiplying and summing.
\end{proof}

\section{Spectral invariants and the boundary period pairing}\label{sec:spectral}

We apply spectrality \eqref{eq:spectrality} and the volume law \eqref{eq:ech-volume-law} to the smoothed fillings. Spectrality confines the limiting values to a fixed discrete set. The volume law then makes the volume constant along the deformation used to recover the boundary period pairing.

\subsection{Spectral limits of the smoothed forms}

Fix a reference form $\mu$ on a closed connected three-manifold $X$ and a label $\Gamma$ with torsion determinant class. Let $g_k$ be the absolute plane-field grades of a $U$-sequence for $\ker\mu$ in that label, with degrees $I_0+2k$ as in Section~\ref{sec:spectral-labels}.

For a contact form $\beta$ whose cooriented kernel is isotopic to $\ker\mu$, take the infimum of the spectral values in the specified grade by setting
\[
 c_k(X,\beta)=
 \inf_{0\ne\sigma\in\operatorname{ECH}_{g_k}(X,\ker\beta,\Gamma)}
 c_\sigma(\beta).
\]
Gray stability guarantees that the indexing sets are nonempty. The infimum allows comparisons using only the common label and grade. In particular scaling, pullback invariance, and \eqref{eq:conformal-comparison} apply to $c_k$.

The graded infima satisfy
\begin{equation}\label{eq:graded-volume-law}
 \lim_{k\to\infty}\frac{c_k(X,\beta)^2}{2k}
 =\int_X\beta\wedge d\beta .
\end{equation}
For each $k$, choose a class in grade $g_k$ with spectral value $b_k$ satisfying $c_k\le b_k\le c_k+1/k$. Apply \eqref{eq:ech-volume-law} to these classes with degrees $I_0+2k$. It gives $b_k=O(\sqrt{k})$, and $\lvert b_k^2-c_k^2\rvert\le 2b_k/k$. Thus the normalized squares have the same limit.

\begin{lemma}\label{lem:deformed-spectral-limit}
Let $X$ be a filling from Section~\ref{sec:cap-models}, with piecewise form $H\mu$ and smoothings $G_\epsilon\mu$. For every smooth one-form $\eta$ on $X$, the forms $\beta_{\epsilon,s}=G_\epsilon\mu+s\eta$ are contact with kernel isotopic to $\ker\mu$ for all sufficiently small $\epsilon$ and $|s|\le s_0$, for some $s_0>0$. For each $k$ the functions $c_k(X,\beta_{\epsilon,s})$ converge uniformly on this interval to a continuous function $c_k^\infty(s)$. Moreover,
\begin{equation}\label{eq:deformed-volume-law}
 \lim_{k\to\infty}\frac{c_k^\infty(s)^2}{2k}
 = V(s):=\int_X H^2\mu\wedge d\mu+2s\int_X H\mu\wedge d\eta+s^2\int_X\eta\wedge d\eta .
\end{equation}
\end{lemma}

\begin{proof}
\emph{Uniform contact bounds.}
The functions $G_\epsilon$ and their convex combinations $G$ are bounded below by a positive constant and uniformly bounded in $C^1$. For $\beta=G\mu+s\eta$ we have
\[
 \beta\wedge d\beta=G^2\mu\wedge d\mu+
 s\bigl(G\mu\wedge d\eta+\eta\wedge d(G\mu)\bigr)+s^2\eta\wedge d\eta.
\]
Relative to $\mu\wedge d\mu$ the density is $G^2+O(|s|)$, uniformly for $|s|\le1$. A fixed sufficiently small $s_0$ makes this density positive and bounded away from zero, including along the path from $s$ to zero. The Reeb fields are uniformly bounded since $\iota_{R_\beta}(\beta\wedge d\beta)=d\beta$ and $d\beta$ is uniformly bounded.

\smallskip\noindent\emph{A spectral comparison independent of the grade.}
For a contact path $\beta_t$ with $0\le t\le1$, the conformal version of Gray stability in Geiges \cite[proof of Theorem~2.20]{Geiges} gives $\varphi_t^*\beta_t=e^{F_t}\beta_0$, where $\varphi_0=\mathrm{id}$ and $F_0=0$. The conformal factor satisfies
\[
 \partial_tF_t=\dot\beta_t(R_{\beta_t})\circ\varphi_t.
\]
Thus the supremum of $\lvert F_1\rvert$ is at most $\int_0^1\|\dot\beta_t(R_{\beta_t})\|_\infty\,dt$. Interpolate linearly first from $G_\epsilon$ to $G_{\epsilon'}$ at fixed $s$, then from $s$ to $s'$ at fixed $G_{\epsilon'}$. The uniform Reeb bound controls the two integrals by a constant times $\|G_\epsilon-G_{\epsilon'}\|_\infty$ and $|s-s'|$, respectively. Pullback invariance and \eqref{eq:conformal-comparison} then give
\[
 e^{-B}c_k(X,\beta_{\epsilon',s'})\le c_k(X,\beta_{\epsilon,s})
 \le e^B c_k(X,\beta_{\epsilon',s'}),\qquad
 B=C\bigl(\|G_\epsilon-G_{\epsilon'}\|_\infty+|s-s'|\bigr),
\]
with $C$ independent of the grade and the smoothing parameters. A comparison with a fixed $\beta_{\epsilon',0}$ and \eqref{eq:graded-volume-law} bound the normalized quantities $a_{k,\epsilon}(s)=c_k(X,\beta_{\epsilon,s})^2/(2k)$ uniformly. The last inequalities therefore give
\[
 |a_{k,\epsilon}(s)-a_{k,\epsilon'}(s')|\le C'B.
\]
Indeed, $B$ is bounded and the right-hand side bounds a uniform constant times $e^{2B}-1$. Since $G_\epsilon\to H$ uniformly, the normalized quantities are uniformly Cauchy in $s$ for fixed $k$, with a continuous limit. Taking square roots gives the claimed convergence of $c_k$.

\smallskip\noindent\emph{Passing the volume law to the limit.}
By Stokes' theorem on the closed $X$, the two linear terms in the volume integral are equal. Thus $V_\epsilon(s)=\int_X\beta_{\epsilon,s}\wedge d\beta_{\epsilon,s}$ is the polynomial on the right of \eqref{eq:deformed-volume-law} with $G_\epsilon$ in place of $H$. This converges uniformly to $V(s)$. For fixed $\epsilon'$ the normalized comparison gives
\[
 \left|\frac{c_k^\infty(s)^2}{2k}-V(s)\right|
 \le C''\|H-G_{\epsilon'}\|_\infty
 + |a_{k,\epsilon'}(s)-V_{\epsilon'}(s)|+|V_{\epsilon'}(s)-V(s)|.
\]
Apply the smooth volume law \eqref{eq:graded-volume-law} to send $k\to\infty$ at fixed $\epsilon'$. Then send $\epsilon'\to0$. This order of limits is justified by the grade-independent comparison and proves \eqref{eq:deformed-volume-law}.
\end{proof}

\subsection{The pairing for a full orbit link}

\begin{proposition}\label{prop:period-pairing}
Suppose $L=\bigcup_{i=1}^rK_i$ is a nonempty full finite orbit link. Write $i_i:\partial_iE_L\hookrightarrow E_L$ for the inclusions. There is a class $\zeta\in H^1(E_L;\mathbb R)$ with
\begin{equation}\label{eq:boundary-period-pairing}
 \langle\zeta,(i_i)_*r_i^*\rangle=T_i\qquad(1\le i\le r).
\end{equation}
\end{proposition}

\begin{proof}
Write $W=\operatorname{span}_{\mathbb R}\{(i_i)_*r_i^*\}_{i=1}^r$. We first show that the period-weighted meridian class $w_L=\sum_iT_i(i_i)_*[m_i]$ belongs to $W$. For this, take any $a\in H^1(E_L;\mathbb R)$ that annihilates $W$.

\smallskip\noindent\emph{A deformation associated to $a$.}
Fill the $i$th boundary torus with the solid-torus cap of Section~\ref{sec:cap-models} using meridian $[\ell_i]+Q_i[m_i]$ for an integer $Q_i>\rho_i$. With $\nu_i=d\theta-\rho_i\,dt$, the cap form away from the core is $T_i\,dt+v\nu_i$ for $v_{0,i}<v\le0$, where $v_{0,i}=-T_i/(Q_i-\rho_i)$.

Choose a smooth closed representative of $a$ on $E_L$ equal to a constant angular form near each boundary. To arrange this, subtract the differential of a cutoff primitive of its difference from the constant form with the same periods on the collar. The hypothesis $\langle a,(i_i)_*r_i^*\rangle=0$ gives that constant form as $a_i\nu_i$, where $a_i=\langle a,(i_i)_*[m_i]\rangle$. Extend by $g_i(v)\nu_i$ on cap $i$, where $g_i=a_i$ near the seam $v=0$ and $g_i=0$ near the core $v=v_{0,i}$. The resulting form $\eta$ on $X$ has $d\eta$ supported in the cap interiors away from the cores.

For small $s$, the limiting form $\lambda+s\eta$ on the open exterior has the same unparametrized trajectories as $\lambda$, because $d\eta=0$ there. In the punctured cap, the limiting form is $T_i\,dt+(v+sg_i(v))\nu_i$. Its differential is $(1+sg_i'(v))\,dv\wedge\nu_i$, and its value on $\partial_t+\rho_i\partial_\theta$ is $T_i$, so the Reeb field is unchanged. The deformation vanishes near the cores. On a fixed seam collar $d\eta=0$, and for the smooth forms one has
\[
 R_{\beta_{\epsilon,s}}
 =\frac{R_{G_\epsilon\mu}}{1+s\eta(R_{G_\epsilon\mu})}.
\]
The time-change factors are uniformly bounded above and away from zero for small $s$. These are precisely the collar and interior hypotheses for the limit result of Section~\ref{sec:trajectory-limits}.

\smallskip\noindent\emph{Why the limit spectral values are constant.}
Fix $k$ and $s$. Choose classes with spectral invariants within an error tending to zero of $c_k(X,\beta_{\epsilon,s})$. By \eqref{eq:spectrality}, these invariants are actions of orbit sets. The actions converge to $c_k^\infty(s)$ by Lemma~\ref{lem:deformed-spectral-limit}, so they are bounded as $\epsilon\to0$. Corollary~\ref{lem:orbitset-limits} gives finitely many limit constituents with fixed multiplicities. Fullness excludes a closed limiting trajectory in the open exterior. Each cap-interior limit has traversal period a multiple of its core period $T_i/(Q_i-\rho_i)$ or, for $\rho_i=p_i/q_i$ rational in lowest terms with $q_i>0$, a multiple of the torus period $q_iT_i$.

At a seam with irrational $\rho_i$ the advances match, so Lemma~\ref{lem:trajectory-limits} excludes the limit. At a rational seam the lemma gives $(h,j)$ with $j=\rho_i h$ and $h\in q_i\mathbb Z_{>0}$, and the same windings for the approximating loops. The action of $G_\epsilon\mu$ tends to $T_i h$ by \eqref{eq:seam-action}. The added action of $s\eta$ is $s a_i(j-\rho_i h)=0$. Thus the limiting action at a seam is again a multiple of $q_iT_i$. Summing with the multiplicities shows that $c_k^\infty(s)$ is a nonnegative integer combination of
\[
 \left\{\frac{T_i}{Q_i-\rho_i}:1\le i\le r\right\}
 \ \cup\ \{q_iT_i:\rho_i=p_i/q_i\in\mathbb Q\}.
\]
The generators are positive and independent of $s$. A sum bounded by $A$ uses any generator $b$ at most $\lfloor A/b\rfloor$ times, so this set of possible values is discrete. Continuity of $c_k^\infty(s)$ forces it to be constant in $s$ for each $k$. The limiting volume law \eqref{eq:deformed-volume-law} then makes $V(s)$ constant as well.

\smallskip\noindent\emph{Computing the derivative and reading the boundary class.}
The identity $V'(0)=0$ gives
\[
 0=\tfrac12 V'(0)=\int_X H\mu\wedge d\eta .
\]
On cap $i$ the integrand is $T_i g_i'(v)\,dt\wedge dv\wedge d\theta$ in the contact orientation. Both angles have period one, so its integral is $T_i(g_i(0)-g_i(v_{0,i}))=T_i a_i$. The exterior contributes zero since $d\eta=0$ there. Therefore $\langle a,w_L\rangle=\sum_iT_i a_i=0$. Since this holds for every $a$ annihilating $W$, it follows that $w_L\in W$.

Choose $x_i\in\mathbb R$ with $w_L=\sum_i x_i(i_i)_*r_i^*$. The boundary class $z=(x_i r_i^*-T_i[m_i])_i$ maps to zero in $H_1(E_L;\mathbb R)$ by this equality. The homology sequence of the pair gives $C\in H_2(E_L,\partial E_L;\mathbb R)$ with $\partial C=z$. Let $\zeta$ be its Poincar\'e--Lefschetz dual \cite[Theorem~3.43]{HatcherAT}. For the cap-product maps $D_E$ and $D_{\partial E}$ defined by the respective fundamental classes, Hatcher's boundary identity \cite[Section~3.3]{HatcherAT} gives in degree one
\[
 \partial D_E(\zeta)=-D_{\partial E}(\zeta|_{\partial E_L}).
\]
The exterior has collar orientation $dt\wedge du\wedge d\theta$ and outward normal $-\partial_u$, so its boundary has orientation $dt\wedge d\theta$. On the $i$th torus this gives $D_{\partial E}([dt])=[m_i]$ and $D_{\partial E}([d\theta])=-[\ell_i]$. Therefore the component $x_i[\ell_i]+(x_i\rho_i-T_i)[m_i]$ of $z$ is dual, with the boundary sign, to
\[
 \zeta|_{\partial_iE_L}=(T_i-x_i\rho_i)[dt]+x_i[d\theta].
\]
Its evaluation on $r_i^*=[\ell_i]+\rho_i[m_i]$ is $T_i$, proving \eqref{eq:boundary-period-pairing}.
\end{proof}

\section{Finite covers and the topology of the exterior}\label{sec:topology}

\subsection{The torsion constraint for mixed fillings}

We will use the same rule for which fillings are permitted in both the ECH argument and the topological argument. For a compact oriented three-manifold $E$ with torus boundary, fix a set of boundary components and orientation-reversing gluings of surface caps $\Sigma_{1,1}\times S^1$ there. On each remaining boundary torus fix a basis $([\ell_i],[m_i])$ and a real number $\rho_i$. A \emph{mixed filling} $X$ attaches the prescribed surface caps and fills the remaining tori with solid tori along primitive meridians $b[\ell_i]+d[m_i]$ satisfying $b>0$ and $d-b\rho_i>0$. Mark one regular fiber of each surface cap and the core of each solid torus.

For the exterior of a nonempty full finite orbit link, take the peripheral data from Section~\ref{sec:peripheral-data}. At each rational return $\rho_i=p_i/q_i$ in lowest terms with $q_i>0$, use the surface-cap construction of Section~\ref{sec:cap-models}, with oriented boundary fiber $q_i[\ell_i]+p_i[m_i]$. At each irrational return the solid-torus cap has matching angular advance $\rho_i$ and realizes every permitted meridian.

For a connected finite cover $\pi\colon X'\to X$ of a marked filling, let $A_\pi\subset H_1(X';\Z)$ be generated by the classes of all closed lifts of powers of the marks. Traversing one mark permutes the sheets over its starting point. A cycle of length $d$ gives a closed lift of the $d$-th power, and all closed lifts over that cycle are powers of this loop up to free homotopy. Thus one generator per cycle suffices. This definition also applies to other manifolds with marked loops.

\begin{proposition}\label{prop:marked-torsion}
For every such mixed filling $X$ of a full finite orbit exterior and every connected finite cover $\pi\colon X'\to X$,
\begin{equation}\label{eq:marked-torsion}
  \Tor H_1(X';\Z)\subset A_\pi.
\end{equation}
\end{proposition}

\begin{proof}
\emph{Choose two integral labels.} Write $\alpha_\epsilon=G_\epsilon\mu$ for the smoothed forms on $X$ and set $\xi'=\ker(\pi^*\mu)$. As in Section~\ref{sec:spectral-labels}, choose $\Gamma_0\in H_1(X';\Z)$ with $c_1(\xi')+2\PD(\Gamma_0)=0$. For any $\tau\in\Tor H_1(X';\Z)$, the determinant Chern classes of the labels $\Gamma_0$ and $\Gamma_0+\tau$ are $0$ and $2\PD(\tau)$, respectively. Both are torsion. Thus each label $\Gamma$ admits a nonzero ECH class $\sigma_\Gamma$. It can be used for every $\epsilon$ since the forms $\pi^*\alpha_\epsilon$ have the common cooriented kernel $\xi'$. For a uniform bound $G_\epsilon\le C$, monotonicity and scaling in \eqref{eq:conformal-comparison} give
\[
 c_{\sigma_\Gamma}(\pi^*\alpha_\epsilon)
 \le Cc_{\sigma_\Gamma}(\pi^*\mu).
\]
By spectrality \eqref{eq:spectrality}, each spectral value is the action of an orbit set in label $\Gamma$. The uniform upper bound permits us to apply Corollary~\ref{lem:orbitset-limits} to these orbit sets along a sequence $\epsilon\to0$. Its free-homotopy conclusion preserves the constituent integral classes upstairs, so the limiting classes with their multiplicities still sum to $\Gamma$ in $H_1(X';\Z)$.

\emph{Identify the limits with marked classes.} A covering projection intertwines the Reeb fields of a contact form and its pullback, so the projected limits satisfy Lemma~\ref{lem:trajectory-limits}. Fullness excludes the open exterior. In a surface cap a limit runs along a fiber. On its gluing torus the two windings form a positive multiple of $(q_i,p_i)$, so the loop is freely homotopic on the torus to a power of the boundary fiber. That fiber is freely homotopic in the cap to the marked fiber. At a matching irrational seam, an integral winding ratio cannot equal the irrational advance, and the only interior limits in the solid-torus cap are traversals of its core. Each of these free homotopies lifts starting from the given loop upstairs, by the covering homotopy property \cite[Proposition~1.30]{HatcherAT}. Its terminal loop is a closed lift of a power of a mark, so each limiting constituent has class in $A_\pi$.

We have shown that $\Gamma_0,\Gamma_0+\tau\in A_\pi$. The subsequences can differ because both conclusions concern the same subgroup. Subtracting in integral homology gives $\tau\in A_\pi$. This also detects classes of order two, since the ECH labels were kept as integral classes even when their determinant Chern classes coincide.
\end{proof}

\subsection{Irreducibility of the full exterior}

The period pairing will rule out a reducing sphere. We attach surface caps so that every possible bounded-period limit is noncontractible in the filling. A reducing sphere would then force a contractible orbit whose period stays bounded as the smoothing parameter tends to zero. The period estimate needed for this argument applies to degenerate forms as well.

For a contact form $\alpha$, let $P_0(\alpha)$ be the infimum of the periods of contractible Reeb traversals, with value $+\infty$ if there are none. Contractibility refers to the parametrized loop, including its multiplicity. For an embedded oriented surface $F$ with inclusion $i_F$, set
\[
 A_F(\alpha)=\tfrac12\int_F |i_F^*d\alpha|.
\]
If $F$ is closed or has Legendrian boundary, then $\int_F i_F^* d\alpha=0$ by Stokes' theorem. Thus $A_F(\alpha)$ is the positive mass of the signed two-form $i_F^*d\alpha$. A standard overtwisted disk has Legendrian boundary and a single elliptic characteristic singularity. Its regular interior leaves run from that point toward the boundary, around which they spiral \cite[Example~9]{dPP}.

\begin{lemma}\label{lem:period-bound}
Let $\mu$ be a smooth contact form on a closed connected three-manifold $X$. If $\ker\mu$ is tight and $S\subset X$ is an embedded sphere whose inclusion is not null-homotopic, then $P_0(f\mu)\le A_S(f\mu)$ for every smooth positive function $f$. If $\ker\mu$ is overtwisted and $D\subset X$ is a standard overtwisted disk, then $P_0(f\mu)\le A_D(f\mu)$ for every such $f$.
\end{lemma}

\begin{proof}
Put $\alpha=f\mu$. For a tight kernel, Hofer's virtual area $v(S)$ is the infimum of $A_S(\beta)/P_0(\beta)$ over tight contact forms $\beta$ on $X$, where the quotient is zero when $P_0(\beta)=+\infty$. Hofer's theorem gives $v(S)\ge1$ because $S$ is not null-homotopic \cite[Theorem~5.1 and footnotes~5 and~7]{Hofer1998}. Substituting $\beta=\alpha$ gives the claimed bound.

For an overtwisted kernel, the same disk $D$ can be used for $\alpha$, since the characteristic foliation depends only on the kernel. Use the Bishop family of $J$-holomorphic disks $G=(a_G,u_G)$ in $\mathbb R\times X$ with boundary in $\{0\}\times D$. The projected boundary of each disk bounds an oriented subdisk $D_G\subset D$. Indeed, it winds once around the elliptic point and meets each regular characteristic leaf once \cite[Propositions~37--40 and proof of Lemma~41]{dPP}.

The Hofer energy $E(G)$ is the supremum of $\int G^*d(\chi(r)\alpha)$ over smooth nondecreasing $\chi\colon\mathbb R\to[0,1]$, where $r$ is the symplectization coordinate \cite[Definition~26]{dPP}. For a cylindrical $J$ compatible with $d\alpha$ on $\ker\alpha$, these integrands are nonnegative on holomorphic curves. Since $a_G=0$ along the boundary, Stokes' theorem gives
\[
 \int_{\mathbb D} G^*d(\chi(r)\alpha)
 =\chi(0)\int_{\partial\mathbb D} u_G^*\alpha
 =\chi(0)\int_{D_G}d\alpha.
\]
Taking $\chi\equiv1$ shows that $E(G)=\int_{D_G}d\alpha\le A_D(\alpha)$. This makes the upper bound in the Stokes argument of \cite[Proposition~40]{dPP} explicit.

The proof of \cite[Lemma~41]{dPP}, applied to the contact foliation with the single leaf $X$, rules out boundary disk bubbling in the chosen Bishop sequence. Interior rescaling gives a nonconstant $J$-holomorphic plane $F=(a,u)\colon\mathbb C\to\mathbb R\times X$. The rescalings and vertical translations preserve the upper energy bound on each compact subdisk, and local smooth convergence gives $E(F)\le A_D(\alpha)$ \cite[proof of Proposition~33]{dPP}.

The puncture at infinity is nonremovable, since a removable puncture would give a nonconstant holomorphic sphere in the exact symplectization. The finite-energy asymptotic theorem gives $R_j\to\infty$ such that the loops $\gamma_j(\theta)=u(R_j e^{2\pi i\theta})$ converge smoothly to a nonconstant parametrized Reeb orbit, up to the orientation of the parameter \cite[Remark~34 and Theorem~36]{dPP}. The sign of the action follows from Stokes' theorem.
\[
 0\le \int_{\gamma_j}\alpha
  =\int_{|z|\le R_j}u^*d\alpha\le E(F)\le A_D(\alpha).
\]
The limiting signed action is nonzero, hence positive, and equals the period of the traversal. The map $u|_{\{|z|\le R_j\}}$ extends $\gamma_j$ over a disk. For all sufficiently large $j$ the loop and its limit are freely homotopic by a short-geodesic homotopy, so the limit is contractible. This proves the estimate for $D$.
\end{proof}

\begin{lemma}\label{lem:irreducibility}
Let $L$ be a nonempty full finite orbit link of a smooth contact form on a closed connected three-manifold. Its compact exterior $E_L$ is irreducible. If $L$ has at least two components, each boundary torus of $E_L$ is incompressible.
\end{lemma}

\begin{proof}
Write $E=E_L$ and let $\zeta\in H^1(E;\mathbb R)$ be the class from Proposition~\ref{prop:period-pairing}. Fill every boundary torus by a surface cap $\Sigma_{1,1}\times S^1$ as in Section~\ref{sec:cap-models}. Denote the closed filling by $X$. Choose the rational cap advance $\rho_i'$ equal to $\rho_i$ at a rational return. At an irrational return choose $\rho_i'>\rho_i$ rational and sufficiently close that
\[
 \big\langle\zeta,[\ell_i]+\sigma[m_i]\big\rangle
 =T_i+(\sigma-\rho_i)\langle\zeta,[m_i]\rangle>0
 \qquad (\rho_i\le\sigma\le\rho_i').
\]
Here and below, boundary classes in pairings with $\zeta$ are included into $E$. A cap traversal is freely homotopic to a positive power of the boundary fiber of slope $\rho_i'$. A closed seam limit has winding class $h([\ell_i]+\sigma[m_i])$, where $h>0$ and $\sigma\in[\rho_i,\rho_i']$, by Lemma~\ref{lem:trajectory-limits}. Consequently every candidate cap or seam limit has a boundary representative with strictly positive $\zeta$-value.

To detect these loops in $\pi_1(X)$, we extend the period pairing using the real upper triangular unipotent matrix group $\mathcal U$. Write $Z(t)=I+tE_{13}$ for its central one-parameter subgroup, where $E_{ij}$ denotes a matrix unit. Map $\pi_1(E)$ to $\mathcal U$ by $g\mapsto Z(\langle\zeta,[g]\rangle)$. For cap $i$, choose generators $a_i,b_i$ of the base group so that $[a_i,b_i]$ represents its section boundary $s_i$, and let $f_i$ be its positively oriented fiber. We regard $s_i$ and $f_i$ as loops on the gluing torus. Put $u_i=\langle\zeta,[s_i]\rangle$ and $v_i=\langle\zeta,[f_i]\rangle$. The assignments
\[
 a_i\longmapsto I+u_i E_{12},\qquad
 b_i\longmapsto I+E_{23},\qquad
 f_i\longmapsto Z(v_i)
\]
define a homomorphism on the cap group, since the fiber image is central. The commutator of the first two matrices is $Z(u_i)$, so the cap and exterior homomorphisms agree on both generators of the boundary torus. Van Kampen's theorem gives a homomorphism $\pi_1(X)\to\mathcal U$ extending the exterior map \cite[Theorem~1.20]{HatcherAT}. Thus any of the boundary representatives above maps to $Z(t)$ with $t>0$. Every cap traversal and seam limit under consideration is therefore noncontractible in $X$.

Suppose an embedded sphere $S\subset\operatorname{int}E$ does not bound a ball in $E$. If $S$ is nonseparating in $E$, it remains nonseparating in $X$. If $S$ separates, each side in $X$ has nontrivial fundamental group. A side containing an attached cap contains a fiber with nontrivial image in $\mathcal U$. A side without a cap coincides with an original side in $E$ and has boundary $S$. If that side were simply connected, capping it by a ball would give a simply connected closed three-manifold, hence $S^3$ by the Poincar\'e theorem \cite[Corollary~1.7.4]{AFW}. Then Alexander's theorem \cite[Theorem~1.1]{Hatcher3M} would make the original side a ball, contrary to the choice of $S$. In both cases $S$ is not null-homotopic in $X$, since a null-homotopic embedded sphere bounds a compact contractible submanifold \cite[Proposition~3.10]{Hatcher3M}.

The smoothed forms $\alpha_\epsilon=G_\epsilon\mu$ on $X$ have a common kernel and uniformly bounded $\|G_\epsilon\|_{C^1}$ by Section~\ref{sec:cap-models}. Since $d\alpha_\epsilon=dG_\epsilon\wedge\mu+G_\epsilon d\mu$, the area $A_F(\alpha_\epsilon)$ is bounded uniformly in $\epsilon$ for a fixed compact surface $F$. In the tight case use the sphere $S$ in Lemma~\ref{lem:period-bound}. In the overtwisted case choose a single standard disk for the common kernel and use it for every smoothing. Thus along any sequence $\epsilon_n\to0$ there are contractible traversals of uniformly bounded periods, obtained by choosing periods at most $P_0(\alpha_{\epsilon_n})+1$.

Lemma~\ref{lem:trajectory-limits} gives a nonconstant limiting loop freely homotopic to these traversals for all sufficiently large indices of a subsequence. The open exterior contains no closed orbit because $L$ is full. Every remaining possibility is a cap traversal or a seam loop, which we have shown to be noncontractible. This is a contradiction, so $E$ is irreducible.

If a boundary torus fails to be $\pi_1$-injective, the Loop Theorem gives a compressing disk \cite[Theorem~3.1]{Hatcher3M}. A regular neighborhood of the torus together with that disk is a solid torus with an open ball removed. Its inner boundary sphere bounds a ball on the other side by irreducibility, so $E$ is a solid torus. In particular this cannot occur when there are at least two boundary tori.
\end{proof}

\subsection{Characters in finite covers}

Write $\operatorname{Tor}H_1(X';\mathbb Z)$ for the subgroup of classes of
finite order. To contradict Proposition~\ref{prop:marked-torsion}, it is
enough to find a finite cover and a character (a homomorphism to a finite
field under addition) that vanishes on every closed lift of every marked
power but takes a nonzero value on a class of finite order. In the
positive-simplicial-volume case we pull back such a character from a
torus bundle. In the graph-manifold case we construct it directly on
a cover of the JSJ pieces.

\begin{lemma}\label{lem:simplicial-torsion}
Let $X$ be a closed, connected, oriented three-manifold of positive
simplicial volume and let a finite collection of loops in $X$ be marked.
There are a finite connected cover $\pi:X'\to X$, a prime $p$, and a
homomorphism $\chi:H_1(X';\mathbb Z)\to\mathbb F_p$ such that
$\chi(A_\pi)=0$ and $\chi(\operatorname{Tor}H_1(X';\mathbb Z))\ne0$.
\end{lemma}

\begin{proof}
We use a torus bundle because its first homology records the monodromy
in a finite summand, and finite covers let us choose which directions in
that summand the character sees. Let $Q$ be the torus bundle with fundamental group
$G=\mathbb Z^2\rtimes_B\mathbb Z$, where
\[
  B=\begin{pmatrix}2&1\\1&1\end{pmatrix},
  \qquad (v,w)(a,k)=(v+B^wa,w+k).
\]
Apply Sun's virtual domination theorem \cite[Corollary~1.3 with $k=1$]{Sun}
to $X$ and $Q$. It gives a
finite connected cover $X_0\to X$ and a degree-one map $f:X_0\to Q$
surjective on fundamental groups. For each marked loop in $X$, choose
one closed lift to $X_0$ for each cycle of its permutation of the sheets.
On a cycle of length $d$ this means a lift of the $d$-th power of the
loop. Every closed lift of a power of the loop is freely homotopic
to a power of one of these chosen lifts. Mark their images under $f$
and choose based representatives $(v_i,w_i)\in G$ of these finitely
many marks in $Q$.

The choice of $p$ has two purposes. The matrix $\overline B$ must have
eigenlines over $\mathbb F_p$, and the determinants used to control the
marks must remain nonzero modulo $p$. The real eigenvalues of $B$
are irrational and have modulus different from one. Thus
$\det(B^{w_i}-I)\ne0$ when $w_i\ne0$, and
$\det(v_i,Bv_i)\ne0$ when $w_i=0$ and $v_i\ne0$. Take an even
positive multiple $b$ of all these nonzero determinants, and take a
prime $p\mid 5b^2-1$. Then $p$ is odd, $p\nmid b$, and
$5=(b^{-1})^2$ in $\mathbb F_p$. This is the discriminant of
$t^2-3t+1$, so the characteristic polynomial of $\overline B$ splits
with distinct roots. Let $U$ be one
of its eigenlines, set $\Lambda=\{v\in\mathbb Z^2:\overline v\in U\}$,
and let $n$ be the order of $\overline B$ in $\mathrm{SL}_2(\mathbb F_p)$.
The sublattice $\Lambda$ is $B$-invariant, so
$G'=\Lambda\rtimes_B n\mathbb Z$ defines a connected finite cover
$Q'\to Q$. For $(v,w)\in G'$ the action of $B^w$ on $\mathbb F_p^2$
is trivial, hence $(v,w)\mapsto\overline v\in U\cong\mathbb F_p$ is
a homomorphism. Conjugation by the base generator of $G'$ acts by
$B^n$ on the fiber lattice, so abelianization gives
\[
      H_1(Q';\mathbb Z)=\mathbb Z\oplus\Lambda/(B^n-I)\Lambda .
\]
Since $B^n-I$ is invertible over $\mathbb Q$, the second summand is
finite. The induced character $\chi_Q$ takes every value in $U$ on
this torsion summand, because the reduction map $\Lambda\to U$
is onto.

For a marked element $(v,w)$ write $(v,w)^j=(s,jw)$. Allowing all
starting sheets means that a closed lift of this power is represented
by a conjugate in $G$ that belongs to $G'$ (the covering-space
criterion in \cite[Section~1.3]{HatcherAT}). Conjugation by $(a,k)$
sends the vector coordinate to $(I-B^{jw})a+B^ks$, whose reduction
is $\overline B^{\,k}\overline s$ because $n\mid jw$. If $w\ne0$,
commutation of $(v,w)$ with its power gives
\[
  (B^w-I)s=(B^{jw}-I)v.
\]
The right side reduces to zero and $\overline B^{\,w}-I$ is
invertible, so $\overline s=0$. If $w=0$ and $v\ne0$, then $s=jv$.
The nonzero determinant $\det(\overline v,\overline B\overline v)$
excludes $\overline v$ from $U$. Invariance of $U$ under
$\overline B$ then shows that $\overline B^{\,k}\overline s$ can
belong to $U$ only when it is zero. The trivial mark has value zero
as well. This proves that $\chi_Q$ kills all lifted marked powers.

Pull back $Q'\to Q$ along $f$. Surjectivity of $f_*$ on $\pi_1$
makes the pullback cover $X'\to X_0$ connected. Its degree equals
that of $Q'\to Q$, so the lifted map $f':X'\to Q'$ still has degree
one. In particular, $f'_*$ is surjective on integral torsion.
Indeed, for $z=\alpha\frown[Q']\in\operatorname{Tor}H_1(Q';\mathbb Z)$,
Poincar\'e duality makes $\alpha\in H^2(Q';\mathbb Z)$ torsion.
Naturality of the cap product \cite[Section~3.3]{HatcherAT} gives
\[
   f'_\ast\big((f')^*\alpha\frown[X']\big)
   =\alpha\frown f'_\ast[X']=\alpha\frown[Q']=z.
\]
The preimage on the left is torsion. Thus the pullback character
$\chi=\chi_Q\circ f'_*$ detects torsion. For a closed lift in $X'$
of a power of an original mark, its projection to $X_0$ is freely
homotopic to a power of a chosen lift. Lifting that free homotopy
to $X'$ shows that the image under $f'$ represents a closed lift
of a marked power in $Q'$. Hence $\chi(A_\pi)=0$ for the composite
cover $\pi:X'\to X$.
\end{proof}

\begin{lemma}\label{lem:graph-torsion}
Let $M$ be a closed, connected, orientable, irreducible graph
manifold that is neither Seifert fibered nor of Sol geometry.
Suppose every marked loop is freely homotopic to a power of a
regular or exceptional fiber of a JSJ piece with negative base
orbifold Euler characteristic. There is a connected finite
cover $\pi:M'\to M$ and a character
$\chi:H_1(M';\mathbb Z)\to\mathbb F_2$ that vanishes on $A_\pi$
and detects a class of order two.
\end{lemma}

\begin{proof}
The construction uses a cover whose incident fiber slopes form a
basis of each gluing torus. To apply Kapovich--Leeb's cover theorem,
use the geometric splitting: replace each JSJ torus bounding an
orientable twisted interval bundle over a Klein bottle by the core
Klein bottle \cite[Proposition~1.9.2]{AFW}. This removes the only
zero-orbifold-Euler-characteristic Seifert pieces that can occur
here. Indeed, the other possibilities with nonnegative base orbifold
Euler characteristic and nonempty boundary are a solid torus and
$T^2\times I$ \cite[Section~2.1]{Hatcher3M}. The former has
compressible boundary, and the latter occurs as a JSJ piece only
in a torus bundle. Gluing two twisted interval bundles produces a
Seifert or Sol manifold \cite[Lemma~1.5.5 and Proposition~1.6.2]{AFW}.
Thus the pieces of the geometric splitting have hyperbolic base
orbifolds. Each marked fiber remains in its piece, since replacing
the torus by the core Klein bottle only adds a collar to that piece.

In Step~2 of \cite[Lemma~2.1]{KapovichLeeb}, a cover defined by
mod-two intersections with the core Klein bottles turns the
splitting surfaces into tori. This cover carries the geometric
splitting to the geometric splitting upstairs by
\cite[Theorem~1.9.3]{AFW}. In particular the gluing tori in the
cover have distinct incident fiber slopes, including a torus that
covers a core Klein bottle. The remaining steps of
\cite[Lemma~2.1]{KapovichLeeb} give a further finite cover with
product pieces $S_v\times S^1$, where each $S_v$ is orientable with
genus at least two and nonempty boundary. The two incident fiber
slopes intersect once on each gluing torus, so the oriented fiber
classes are an integral basis of its first homology. Denote this
composite cover by $M_0\to M$. The construction pulls back the
fibrations, so the preimage of a marked regular or exceptional
fiber consists of product fibers.

On a product piece $S_v\times S^1$ there are two homological
conditions on boundary characters. All their values on the
positively oriented fiber must coincide, and the values on the
oriented section boundaries $\partial S_v\times\{*\}$ must sum to
zero. These conditions suffice because all fiber classes are equal and the
only relation among the boundary curves of $S_v$ is their sum,
so the handle generators may be assigned freely. Characters that
agree on shared tori define a character on the glued manifold, by
assigning zero to the stable letters in the graph-of-groups
presentation \cite[Chapter~I, Section~5.1]{Serre}.

Take the cyclic four-fold cover $M_1\to M_0$ defined by the
character to $\mathbb Z/4$ sending one handle generator of each
$S_v$ to $1$ and every other generator to zero. The kernel gives
one connected lift of each piece because its character is onto,
and four degree-one lifts of every gluing torus because its
character vanishes there. The lifted pieces are still products
since the character on a piece is pulled back from its base.

On each gluing torus of $M_1$ prescribe value $1\in\mathbb F_2$
on both incident fibers. This specifies a character because the
two fibers are a basis. At each incidence of an original boundary
torus, the same section-boundary value occurs four times in the
lifted piece. The sum of all these values is therefore zero
modulo two. The characters extend over the pieces and glue to
define a double cover $M'\to M_1$. It is connected over every gluing
torus and every piece because the defining character takes value
$1$ on the fiber. Each fiber lifts to one circle of degree two,
so the induced map on each base has degree one. The lifted bundle
is oriented and trivial over its base surface with boundary.

Fix a gluing torus of $M_0$, with oriented incident fiber classes
$f_v,f_w$, and choose three of its four lifts $T_1,T_2,T_3$ in
$M'$. In the basis $(f_v,f_w)$, the image of each $H_1(T_a;\mathbb Z)$
is $\{(m,n):m+n\equiv0\bmod2\}$. Let $u_a,h_{v,a},h_{w,a}$ map to
$f_v-f_w,2f_v,2f_w$, respectively. The pairs $(u_a,h_{v,a})$ and
$(u_a,h_{w,a})$ are both bases of this lattice, and
\[
           2u_a=h_{v,a}-h_{w,a}.
\]
Write $x_a$ for the image of $u_a$ in $H_1(M';\mathbb Z)$. The classes
of the two lifted fibers on the right are independent of $a$ in
$H_1(M';\mathbb Z)$ because the lift of each piece is connected
and its fiber orientation is fixed. Subtracting the relations for
$a=1$ and $a=3$ gives $2(x_1-x_3)=0$.

On $T_1$ and $T_2$ prescribe value $1$ on $u_a$ and zero on the
lifted fibers. Take the zero character on every other torus.
Since $u_a$ generates the quotient by either incident fiber, this
assigns section-boundary value $1$ at both incidences of each of
$T_1,T_2$. Thus each side of the original torus contributes two
ones to the lifted boundary sum, even if the original torus joins
a piece to itself. Using $T_2$ is what allows the relation on each
piece to hold while distinguishing $x_1$ from $x_3$. The resulting
character $\chi:H_1(M';\mathbb Z)\to\mathbb F_2$ satisfies
$\chi(x_1-x_3)=1$, so $x_1-x_3$ has order two. Finally, a free
homotopy of an original marked power to a fiber power lifts from
any given closed lift. Its terminal loop is a power of a lifted
fiber, which $\chi$ kills. This proves $\chi(A_\pi)=0$ for the
composite cover.
\end{proof}

\subsection{Seifert fiber slopes and the elliptic orbit span}

\begin{proposition}\label{prop:seifert-alignment}
Let $E$ be a compact, connected, orientable, irreducible
three-manifold with at least three boundary components, all
incompressible tori. Specify surface caps and permitted solid-torus
fillings as in the mixed filling construction. Suppose that every
permitted mixed filling $X$ and every connected finite cover
$\pi:X'\to X$ satisfy
\[
     \operatorname{Tor}H_1(X';\mathbb Z)\subset A_\pi
\]
for the marked fibers and cores. Then $E$ is Seifert fibered
and its regular fiber slope agrees with the prescribed surface-cap
fiber slope on every torus assigned a surface cap.
\end{proposition}

\begin{proof}
Cut $E$ into its Seifert and hyperbolic JSJ pieces as in
Section~\ref{sec:peripheral-data}. We choose the solid-torus slopes
so that filling preserves the type of each piece. On each hyperbolic piece,
fill only the cusps assigned solid tori, with permitted meridians
$[\ell_i]+N[m_i]$ for $N>\rho_i$. Their lengths in fixed Euclidean
cusp sections tend to infinity with $N$. Simultaneous hyperbolic
Dehn filling keeps these pieces hyperbolic for large $N$ and leaves
all other cusps unfilled \cite[Theorem~5.8.2]{Thurston}.

Every Seifert piece $P$ meeting $\partial E$ has negative base
orbifold Euler characteristic $\chi_P$. The exceptions with
nonnegative characteristic are a solid torus, a twisted interval
bundle over the Klein bottle, and $T^2\times I$
\cite[Section~2.1]{Hatcher3M}. When $P\ne E$ it has an external
torus and an internal one. The one-boundary exceptions are thus
excluded, and a $T^2\times I$ with an external boundary would make
its internal torus boundary parallel, contrary to JSJ minimality
\cite[Proposition~1.6.2]{AFW}. When $P=E$ it has at least three
boundary tori, which excludes all three exceptions.

The effect of Seifert filling is controlled by the geometric
intersection number with the regular fiber. At a torus of $P$
assigned a solid torus, write the primitive fiber class as
$a_i[\ell_i]+c_i[m_i]$. Choose an integer $Q_i>\rho_i$ with
$c_i-Q_i a_i\ne0$. The meridians
\[
        s_i(n)=n[\ell_i]+(nQ_i+1)[m_i],\qquad n\ge1,
\]
are primitive since $\gcd(n,nQ_i+1)=1$, and permitted since
$nQ_i+1-n\rho_i>0$. Their distances from the fiber slope are
$\delta_i(n)=\lvert n(c_i-Q_i a_i)-a_i\rvert\to\infty$. For a
nonzero intersection number $\delta_i$ the filling solid torus
extends the fibration, with the core a fiber of multiplicity
$\delta_i$ \cite[Section~2.1]{Hatcher3M}. In the base this attaches
a disc with one cone point of order $\delta_i$, increasing the
orbifold Euler characteristic by $1/\delta_i$. Choose all these
distances so that $\sum_i1/\delta_i<-\chi_P$ on each piece.

Absorb into $P$ every adjacent surface cap whose fiber slope
matches that of $P$. The slope criterion makes the gluing fiber
preserving up to isotopy \cite[Lemma~1.5.3]{AFW}. In the base the
gluing attaches a once-punctured torus of Euler characteristic $-1$. If
there are $k$ matching caps, the base characteristic of the
resulting piece is $\chi_P+\sum_i1/\delta_i-k<0$. Keep all other
surface caps as separate pieces. This defines the closed filling $X$
and a decomposition of $X$ along the old JSJ tori and the seams
of the separate caps.

Each remaining gluing torus is incompressible in its adjacent
pieces. For a filled hyperbolic piece it is a cusp torus. In an
enlarged Seifert piece or a separate cap, a boundary curve of
the hyperbolic base orbifold has infinite order in its orbifold
group. The projection to the orbifold group has infinite cyclic
kernel generated by a regular fiber \cite[Lemmas~3.1--3.2]{Scott}.
A relation between a section and a fiber on a boundary torus
therefore forces the section exponent to vanish after projection
and then forces the fiber exponent to vanish. This proves
boundary injectivity on $\pi_1$. By Scott \cite[Lemma~3.1]{Scott},
the interiors of these Seifert pieces have universal cover $\R^3$.
This implies irreducibility by Hatcher \cite[Proposition~1.6]{Hatcher3M}.
Unaffected pieces retain their original incompressibility and
irreducibility. The graph-of-groups normal form embeds the
torus groups in $\pi_1(X)$, also for a self-gluing
\cite[Chapter~I, Section~5]{Serre}, and gluing along these
incompressible tori preserves irreducibility
\cite[Section~1.2, item~(5)]{Hatcher3M}.

If there is a hyperbolic piece $H$, then the Gromov norms $\|X\|\ge\|H\|>0$ by
additivity under incompressible torus gluing and the relative
hyperbolic volume formula \cite[Theorems~13.2.2--13.2.3]{Bessieres}.
This also applies when $H=X$. Lemma~\ref{lem:simplicial-torsion}
would contradict the assumed torsion inclusion for this particular
permitted filling. Consequently every piece is Seifert fibered.

If a gluing torus remains, the remaining tori are exactly the
JSJ tori of $X$. Indeed, each enlarged Seifert piece and each
separate cap has negative base orbifold Euler characteristic,
so its fiber slope is unique \cite[Theorem~1.5.2]{AFW}. Along an
old JSJ torus the slopes are preserved, including the possible
choices of slope of an unaffected twisted interval bundle.
Along a separate cap the two slopes differ by construction.
The JSJ criterion \cite[Proposition~1.6.2]{AFW} therefore applies
also to self-gluings. This makes $X$ a non-Seifert graph manifold.
Choose a piece obtained from one that met $\partial E$. Its
base characteristic is negative. Its boundary is nonempty because
a closed piece would be all of the connected manifold $X$ and
would leave no gluing tori. Its fundamental group
surjects onto a virtually nonabelian free orbifold group. The
JSJ pieces of closed orientable Sol manifolds have virtually
abelian fundamental groups, being torus collars or twisted
interval bundles \cite[Proposition~1.9.2\textup{(1)}]{AFW}.
Thus $X$ meets the non-Sol hypothesis of Lemma~\ref{lem:graph-torsion}.

Every surface-cap mark is a regular fiber of a piece with negative
base characteristic, whether the cap was absorbed or stands alone.
Each solid-torus mark is a regular or exceptional fiber in the
extended Seifert fibration. Lemma~\ref{lem:graph-torsion} now
contradicts the torsion inclusion. Thus no gluing torus remains.
The construction retained every old JSJ torus and every
mismatched cap seam. Hence $E$ was a single Seifert piece, and
every prescribed surface-cap slope is its regular fiber slope.
\end{proof}

\begin{corollary}\label{cor:elliptic-span}
Let $L=K_1\cup\cdots\cup K_r$ be the full finite link of simple
Reeb orbits of a smooth contact form $\lambda$ on a closed connected
three-manifold $Y$, with $r\ge3$. The exterior $E=E_L$ is Seifert
fibered, with the periodic-ray slope at each rational return as its
regular fiber slope. The irrationally elliptic components of $L$
span over $\mathbb Q$ the homology classes of all simple Reeb orbits
in $Y$.
\end{corollary}

\begin{proof}
Lemma~\ref{lem:irreducibility} gives irreducibility and
incompressible boundary. Proposition~\ref{prop:marked-torsion}
applies to all of the prescribed mixed fillings, so
Proposition~\ref{prop:seifert-alignment} gives the Seifert fibration
and the required slopes.

Write the regular fiber class on the $i$-th boundary torus as
$a_i[\ell_i]+b_i[m_i]$, with image $h_i$ in $H_1(E;\mathbb Q)$.
The preimage of an embedded arc joining two boundary components
of the base and avoiding cone points is a circle bundle over an
interval, hence an annulus. Its boundary shows $h_i=\pm h_j$,
with the sign allowing for the chosen fiber orientations.

At a rational return $\rho_i=p_i/q_i$ in lowest terms, slope
alignment gives $(a_i,b_i)=\pm(q_i,p_i)$. Consequently $a_i\ne0$
and $h_i=a_i r_i^*$ in $H_1(E;\mathbb R)$. Apply the boundary
period pairing of Proposition~\ref{prop:period-pairing} to obtain
\[
      \lvert\langle\zeta,h_i\rangle\rvert=|a_i|T_i.
\]
If every return were rational, the left sides would all be the
same positive number $c$ because the $h_i$ agree up to sign.
Then $T_i=c/|a_i|=(D/|a_i|)(c/D)$ for
$D=\operatorname{lcm}(|a_1|,\ldots,|a_r|)$. Thus every period
would be an integer multiple of $c/D$. This contradicts
Cristofaro-Gardiner--Hutchings's incommensurability theorem for
a contact form with finitely many simple Reeb orbits
\cite[Theorem~1.3]{CGH_two}.

For an irrational return the transverse linearized map has no
real eigenline, since a real eigenline gives a ray of period one
or two. Its nonreal eigenvalues are conjugates of modulus one
because it is a real symplectic map of dimension two. If their
angle were a rational multiple of $2\pi$, a power of the map
would fix every ray. Thus every orbit with an irrational return
is irrationally elliptic.

Fix one such orbit $K_k$. Under $H_1(E;\mathbb Q)\to H_1(Y;\mathbb Q)$,
the meridian bounds a disc and the longitude maps to the orbit
class. Therefore the relation $h_i=\pm h_k$ becomes
$a_i[K_i]=\pm a_k[K_k]$. For each rational return $a_i\ne0$, so
its orbit class lies in the span of the irrationally elliptic
orbit classes. Together with the irrational-return components,
these account for the full finite orbit link.
\end{proof}

\section{Orbit-preserving surgery}\label{sec:surgery}

We replace selected irrationally elliptic orbits by solid-torus cores. To keep the original flow on the complement, the contact form must extend smoothly across the gluing torus. To keep the orbit count, the torus must be invariant and aperiodic, and the cap must have exactly one simple orbit. The cap model comes from surgery along invariant tori with linear flow \cite[Sections~2.2--2.3, especially Theorem~2.2]{EtnyreGhrist}. We obtain the matching needed at the gluing torus by showing that the return map agrees with an irrational rotation to every Taylor order at the original core.

\begin{lemma}\label{lem:rotational-jet}
Let $K$ be an irrationally elliptic simple Reeb orbit of a smooth contact form. Suppose that only finitely many simple Reeb orbits are contained in some tubular neighborhood of $K$. On a transverse disk through $K$ there are smooth symplectic coordinates for the restriction of $d\lambda$ in which the first-return map has the Taylor series of an irrational rotation at the center.
\end{lemma}

\begin{proof}
\emph{The formal normal form.}
Write $T$ for the least period, $\varphi_\lambda^t$ for the Reeb flow and $\iota$ for the disk parametrization. The implicit function theorem gives a smooth return germ $P$ and a smooth time $\tau$ with $\tau(0)=T$. By shrinking the disk, the portion of the core trajectory away from its crossing stays disjoint from the disk, so this branch is the first return. Differentiating $\iota(Pz)=\varphi_{\lambda}^{\tau(z)}(\iota(z))$ gives a fixed-time flow term and a term in the Reeb direction with coefficient $d\tau$. Since the flow preserves $\lambda$ and $\lambda(R_\lambda)=1$, we obtain
\begin{equation}\label{eq:surgery-return}
P^*(\iota^*\lambda)=\iota^*\lambda+d\tau.
\end{equation}
Taking exterior derivatives shows that $P$ preserves the disk area form $\iota^*d\lambda$. Projection along the Reeb line identifies its derivative at $0$ with the transverse linearized return. In Darboux coordinates $z=x+iy$, a further linear symplectic conjugacy gives $DP(0)=\operatorname{Rot}_{\rho}$, where $\operatorname{Rot}_{a}(z)=e^{2\pi i a}z$ and $\rho\notin\mathbb Q$ is the framed rotation number.

Put $u=\pi|z|^2$. The irrationality of $\rho$ gives the nonresonance in Birkhoff's formal normal form theorem for smooth symplectic germs \cite[Section~1.1]{Krikorian}. A formal symplectic conjugacy tangent to the identity makes $P$ formally equal to $z\mapsto e^{2\pi i\Omega(u)}z$, where $\Omega\in\mathbb R[[u]]$ and $\Omega(0)=\rho$. Realize the formal coordinate change by a smooth local diffeomorphism $h$ using the multivariable Borel theorem \cite[Lemma~2.2]{FassinaPan}. The coordinate change preserves area to every Taylor order, so $h^*(dx\wedge dy)=b(x,y)\,dx\wedge dy$ with $b-1$ flat at $0$, meaning that all its derivatives vanish there. The map
\[
\Psi(x,y)=\left(x,\int_0^y b(x,s)\,ds\right)
\]
has the identity Taylor series and satisfies $\Psi^*(dx\wedge dy)=h^*(dx\wedge dy)$. Thus $h\circ\Psi^{-1}$ realizes the same formal change by a genuine symplectic coordinate map. We now work in these coordinates.

\emph{A nonconstant term produces periodic points.}
Suppose that the first nonconstant term of $\Omega$ is $c_0u^k$, with $k\geq1$ and $c_0\ne0$. For this argument use $P^{-1}$ in place of $P$ when $c_0<0$. Write $c=|c_0|>0$ for the resulting coefficient and $\rho_0$ for the resulting constant term. The nonconstant term produces a twist on small annuli, as in \cite[Section~7.3]{HasselblattKatok}. Set $I=u/\varepsilon$, $\delta=\varepsilon^k$, and $\theta=\arg(z)/(2\pi)$. The angular advance changes by order $\delta$ across an annulus at scale $u\sim\varepsilon$, so we take order $\delta^{-1}$ iterates to make this change large enough to cross an integer. On the lifted strip $1\le I\le5$ the rescaled map $P_\varepsilon$ satisfies
\begin{equation}\label{eq:surgery-model}
P_\varepsilon=S_\varepsilon+O_{C^1}(\varepsilon\delta),\qquad
S_\varepsilon(\theta,I)=(\theta+\rho_0+c\delta I^k,I).
\end{equation}
Indeed, the difference from $z\mapsto e^{2\pi i(\rho_0+cu^k)}z$ is $O(|z|^{2k+3})$, with derivative $O(|z|^{2k+2})$. Rescaling $z=\sqrt\varepsilon\,w$ gives an error $O_{C^1}(\varepsilon^{k+1})$ on the fixed annulus $1\le\pi|w|^2\le5$. The model image remains bounded away from the origin there. Hence passing to angular lifts and radial coordinates preserves the estimate, choosing the angular lift whose displacement approaches $\rho_0$ at the center.

Fix $A>0$ with $Ac(4^k-2^k)>3$ and put $q=\lceil A/\delta\rceil$. For starting points with $2\le I\le4$, the accumulated radial displacement up to any first exit from $1\le I\le5$ is at most $O(q\varepsilon\delta)=O(\varepsilon)$. This is less than the distance to either boundary for small $\varepsilon$, so all $q$ iterates stay in the larger strip. Moreover $\|DP_\varepsilon\|\le1+C\delta$, so $\|D(P_\varepsilon^n)\|$ is bounded uniformly for $n\le q$. Thus each radial increment, as a function of the starting point, is $O_{C^1}(\varepsilon\delta)$ by \eqref{eq:surgery-model} and the chain rule. Summing gives $I_n=I+O_{C^1}(\varepsilon)$ for the radial coordinate after $n$ steps. The angular increment at this step is $\rho_0+c\delta I_n^k+O_{C^1}(\varepsilon\delta)=\rho_0+c\delta I^k+O_{C^1}(\varepsilon\delta)$. Summing again gives
\begin{equation}\label{eq:surgery-iterate}
P_\varepsilon^q=S_\varepsilon^q+O_{C^1}(\varepsilon)\qquad(2\le I\le4).
\end{equation}

Write $\Theta_q$ for the angular component of $P_\varepsilon^q$. By \eqref{eq:surgery-iterate}, $\partial_I(\Theta_q-\theta)=q c\delta k I^{k-1}+O(\varepsilon)$ is strictly positive on $2\le I\le4$ for small $\varepsilon$. The model displacements at $I=2,4$ differ by more than $3$. Choose an integer $p$ between them at distance greater than $1$ from both. Then $\Theta_q(\theta,2)-\theta<p<\Theta_q(\theta,4)-\theta$ for every $\theta$. The equation $\Theta_q(\theta,I)-\theta=p$ defines a smooth periodic graph $I=f(\theta)$ by the implicit function theorem, as in the graph argument of \cite[Section~4, Remark~3]{ChencinerElliptic}. On this graph the angular coordinate is unchanged modulo one under the $q$th iterate, so its image is another graph $I=g(\theta)$ with the same orientation by increasing angle.

It remains to find an angle with the same radial coordinate on the two graphs. On the disk, $\beta_0=(x\,dy-y\,dx)/2=u\,d\theta$ is a primitive of the area form. Its pullback under the chosen germ differs from $\beta_0$ by an exact form on a small disk, since the difference is closed and the disk is contractible. Every intermediate graph stays in that disk, so integrating $\beta_0$ gives the same value on each iterate. In particular,
\[
\varepsilon\int_{\mathbb R/\mathbb Z} \bigl(g(\theta)-f(\theta)\bigr)\,d\theta=0.
\]
Thus $g-f$ vanishes somewhere, and at that angle the iterate fixes the point. This yields a periodic orbit of the return map, with the cycle read in the opposite order if we used the inverse. Its disk points all satisfy $\varepsilon\le u\le 5\varepsilon$. Choose a smaller tube about $K$ disjoint from the finitely many other simple orbits contained in the original tube. For small $\varepsilon$, every return segment of the periodic cycle stays in that smaller tube. Indeed, all its initial conditions approach the center uniformly, the return times approach $T$ uniformly, and the flow is continuous on a compact time interval containing $[0,T]$. The cycle therefore gives a simple Reeb orbit in the smaller tube distinct from $K$, a contradiction. Hence $\Omega$ is constant.
\end{proof}

\begin{proposition}\label{prop:elliptic-surgery}
Let $L_* = K_1\cup\cdots\cup K_r$ be a finite link of irrationally elliptic simple orbits of $\lambda$. Assume that the return germ at each component has the rotational Taylor series of Lemma~\ref{lem:rotational-jet}. Fix framings with longitudes $\ell_i$, meridians $m_i$, and rotation numbers $\rho_i$. For arbitrary integers $Q_i>\rho_i$, the Dehn filling $Y'$ of $E_{L_*}$ along $[\ell_i]+Q_i[m_i]$ carries a smooth contact form $\lambda'$ with the following properties. Its restriction to the open exterior is identified with $(Y\setminus L_*,\lambda)$ by a diffeomorphism. Each gluing torus is invariant and has no closed trajectory. The only simple orbit in each new solid torus is its core, which is represented by $-[m_i]$ under the boundary inclusion.
\end{proposition}

\begin{proof}
\emph{Matching the contact form at the ray torus.}
It suffices to work with one component. Keep $T,\rho,P,\beta_0$ as in the previous proof and choose a disk parametrization $\iota_0$ with $\iota_0^*d\lambda=d\beta_0$. On a smaller disk $\iota_0^*\lambda=\beta_0+df$ with $f(0)=0$. Replacing $\iota_0(z)$ by $\iota(z)=\varphi_\lambda^{-f(z)}(\iota_0(z))$ gives a transverse disk with $\iota^*\lambda=\beta_0$. Indeed, a time shift by a function $g$ adds $dg$ to the pullback of $\lambda$. The shifted return time is $\tau(z)=\tau_0(z)+f(z)-f(Pz)$, and the return map remains $P$. Formula \eqref{eq:surgery-return} now gives $d\tau=P^*\beta_0-\beta_0$. The right-hand side is flat because $P$ has the Taylor series of $\operatorname{Rot}_{\rho}$ and $\operatorname{Rot}_{\rho}^*\beta_0=\beta_0$. Since $\tau(0)=T$, the variable return time agrees with the constant $T$ to every Taylor order as well.

The suspension parametrization $\Phi(s,z)=\varphi_\lambda^s(\iota(z))$ pulls $\lambda$ back to $ds+\beta_0$. Its end transition is $G(s,z)=(s-\tau(z),Pz)$. For the constant-time rotation model the coordinates $(s,z)=(Tt,\operatorname{Rot}_{-\rho t}w)$ make $t$ periodic with $w$ fixed. For the actual return use this model near $t=0$ and use the inverse of the end transition near $t=1$. Explicitly, for $0\le t\le1$ set
\[
z_-=\operatorname{Rot}_{-\rho t}w,\qquad
z_+=P^{-1}(\operatorname{Rot}_{-\rho(t-1)}w).
\]
Choose a smooth cutoff $\chi(t)$ equal to zero near $0$ and one near $1$. Compose $\Phi$ with
\begin{equation}\label{eq:surgery-suspension}
\bigl(Tt+\chi(t)(\tau(z_+)-T),\ z_-+\chi(t)(z_+-z_-)\bigr).
\end{equation}
After shrinking the disk uniformly in $t$, the pair stays in the suspension domain. For $t$ near $1$, its image under $G$ is $(T(t-1),\operatorname{Rot}_{-\rho(t-1)}w)$, which is the formula near $0$ with $t-1$ in place of $t$. This gives smooth periodic coordinates. On $w=0$ the map parametrizes $K$ once, and its disk derivative is transverse along $K$. The inverse function theorem and compactness give an embedding on a smaller tube. In the chosen framing the disk derivative along $K$ is $M(t)\operatorname{Rot}_{-\rho t}$, where $M(t)$ is the transverse linearized flow in the initial disk basis. This is the zero-winding periodic frame from Section~\ref{sec:boundary-coordinates}, so the coordinates give the prescribed peripheral classes.

Both corrections in \eqref{eq:surgery-suspension} to $(Tt,\operatorname{Rot}_{-\rho t}w)$ are flat along $w=0$. It follows by pullback of $ds+\beta_0$ that in the punctured tube, with $u=\pi|w|^2$ and $\theta=\arg(w)/(2\pi)$,
\begin{equation}\label{eq:surgery-flat}
\lambda=T\,dt+u(d\theta-\rho\,dt)+\eta,
\end{equation}
where $\eta$ has smooth Cartesian coefficients flat along $w=0$. To see that they can be extended by zero across $u=0$ in the squared-radius collar, use $\partial_u=(2u)^{-1}w\cdot\nabla_w$ and $\partial_\theta=2\pi Jw\cdot\nabla_w$. Both Cartesian coefficients and their derivatives vanish to arbitrarily high order in $|w|$. The factors $u^{-1}$ from the polar coordinate change and any fixed number of differentiations are therefore absorbed by this vanishing. All derivatives of the polar coefficients of $\eta$ are $O(u^N)$ for every $N$, uniformly in $t,\theta$, giving a smooth flat extension.

\emph{Filling and counting the orbits.}
Use the compactification of Section~\ref{sec:boundary-coordinates} with the squared-radius collar defined by the new suspension coordinates. It is a smooth compact exterior with the specified longitudes and meridians. Attach the cap \eqref{eq:solid-cap} and identify its signed boundary coordinate $v$ with $u$ across the seam. On the cap side its form is exactly the model $T\,dt+u(d\theta-\rho\,dt)$ in \eqref{eq:surgery-flat}. On the exterior side the difference $\eta$ extends by zero, so this glues the original exterior form smoothly. The model volume at $u=0$ is $T\,dt\wedge du\wedge d\theta$. There the Reeb field is $T^{-1}(\partial_t+\rho\partial_\theta)$, because the first derivatives of $\eta$ vanish. It is tangent to the seam and has no closed trajectories by the irrationality of $\rho$. Uniqueness of solutions of the Reeb equation makes the seam invariant.

For the slope $[\ell]+Q[m]$, use longitude and meridian angles $(s',\vartheta)$ of period one, with $t=\vartheta$ and $\theta=-s'+Q\vartheta$. Thus the meridian circle goes to the filling slope and the longitude goes to $-[m]$. With $\kappa=Q-\rho>0$, the cap form is
\[
-v\,ds'+(T+\kappa v)\,d\vartheta,
\qquad -T/\kappa<v\le0.
\]
At $v=-T/\kappa$ the $\vartheta$-circle collapses smoothly, as in the solid-torus model of Section~\ref{sec:cap-models}. Here $T+\kappa v=\kappa r^2$ with $r^2=v+T/\kappa$, so the disk-angle term is smooth in Cartesian coordinates. For related collapses of linear-flow boundaries see \cite[Section~5.2, Step~2]{HT_stable} and \cite[proof of Lemma~3.1]{CardonaRechtman}. On every noncore torus the Reeb field is $T^{-1}(\partial_\vartheta+\kappa\partial_{s'})$. Every trajectory on such a torus is aperiodic, since $\kappa$ is irrational. On the core the disk-angle field vanishes and the Reeb field is $(\kappa/T)\partial_{s'}$. Thus there is exactly one new simple orbit and it represents $-[m]$ with its Reeb orientation. Carry out the construction in disjoint tubes. The gluing tori separate the flow on the cap interiors from the original flow on the open exterior, so these are all the new simple orbits.
\end{proof}

\begin{corollary}\label{cor:surgery-quotient}
Suppose that $\lambda$ has finitely many simple Reeb orbits and that $K_1,\ldots,K_r$ are irrationally elliptic simple orbits with linearly independent classes in $H_1(Y;\mathbb Q)$. Put $W_* = \operatorname{span}_{\mathbb Q}\{[K_1],\ldots,[K_r]\}$. The surgeries of Proposition~\ref{prop:elliptic-surgery} give a smooth contact form $\lambda'$ on a closed connected $Y'$ with the same number of simple orbits and
\begin{equation}\label{eq:surgery-quotient}
H_1(Y';\mathbb Q)\simeq H_1(Y;\mathbb Q)/W_*,\qquad
H_{\mathrm{orb}}(Y',\lambda')\simeq H_{\mathrm{orb}}(Y,\lambda)/W_*.
\end{equation}
Each new core is rationally null-homologous.
\end{corollary}

\begin{proof}
The return hypotheses follow from Lemma~\ref{lem:rotational-jet}. The unfilled orbits are preserved by the exterior diffeomorphism. There is precisely one new core for each deleted orbit and no periodic orbit on a gluing torus, so the orbit count is unchanged.

Write $E_*=E_{L_*}$. The homology calculation has two parts. First we show that removing the cores leaves rational first homology unchanged. By excision \cite[Theorem~2.20]{HatcherAT}, the pairs (solid torus, boundary torus) compute $H_k(Y,E_*;\mathbb Q)$. The meridian disks give $H_2(Y,E_*;\mathbb Q)=\mathbb Q^r$, and $H_1(Y,E_*;\mathbb Q)=0$. The map to relative homology records intersections with $K_i$, since the Thom class of each tubular neighborhood evaluates to one on its oriented meridian disk. The relevant exact sequence is
\[
H_2(Y;\mathbb Q)\xrightarrow{A\mapsto (A\cdot[K_i])_i}
\mathbb Q^r\xrightarrow{\partial}H_1(E_*;\mathbb Q)
\longrightarrow H_1(Y;\mathbb Q)\longrightarrow 0.
\]
The first arrow is onto. Indeed, under Poincar\'e duality \cite[Theorem~3.30]{HatcherAT}, it is the evaluation of $H^1(Y;\mathbb Q)$ on the independent classes $[K_i]$. Exactness then identifies $H_1(E_*;\mathbb Q)$ with $H_1(Y;\mathbb Q)$ and makes every old meridian, an image under $\partial$, zero in $H_1(E_*;\mathbb Q)$.

Next apply Mayer--Vietoris  sequences to the new filling \cite[Section~2.2]{HatcherAT}. Each boundary component corresponds to a distinct filling torus, so the map from the direct sum of the boundary $H_0$ groups is injective. In degree one we therefore impose just the two relations from a basis of each boundary torus. The filling meridian $[\ell_i]+Q_i[m_i]$ vanishes in the cap. Its exterior image corresponds to $[K_i]$ in $H_1(Y;\mathbb Q)$. The cap longitude $-[m_i]$ represents the new core, and its exterior image is zero. Thus each basis pair kills the class $[K_i]$ and the new core class, giving the first quotient in \eqref{eq:surgery-quotient}. The surviving orbits give the images of their original classes under the same quotient. Adding the new cores contributes zero, which gives the second quotient.
\end{proof}

\section{Proof of the dichotomy}\label{sec:conclusion}

\begin{proof}[Proof of Theorem~\ref{thm:main}]
For torsion $c_1(\xi)$ the dichotomy follows from the theorem of Cristofaro-Gardiner, Hryniewicz, Hutchings and Liu \cite[Theorem~1.1]{CGHHL_JAMS}. Suppose then that $c_1(\xi)$ has infinite order and that the number $r$ of simple orbits is finite. The bound $r\ge3$ follows from \cite[Theorem~1.7(a)]{CGHP} and allows us to apply Corollary~\ref{cor:elliptic-span} to the full orbit link. Let $W=\Horb(Y,\lambda)\subset H_1(Y;\Q)$ be the rational span of all simple orbit classes. Corollary~\ref{cor:chern-span} gives $\PD^{-1}(c_1(\xi)_\Q)\in W$. The rational class is nonzero because $c_1(\xi)$ has infinite order in the finitely generated group $H^2(Y;\Z)$.

By Corollary~\ref{cor:elliptic-span}, choose irrationally elliptic simple orbits $K_1,\ldots,K_d$ whose classes form a basis of $W$. Corollary~\ref{cor:surgery-quotient} applied to this sublink gives a smooth contact form $\lambda'$ on a closed connected three-manifold $Y'$ with
\[
 \#\{\text{simple Reeb orbits of }\lambda'\}=r,
 \qquad \Horb(Y',\lambda')\simeq W/W=0.
\]
Here the unchanged orbits map to the quotient and the new core classes vanish over~$\Q$. Applying Corollary~\ref{cor:chern-span} to $\lambda'$ gives $c_1(\ker\lambda')_\Q=0$. The kernel of rationalization in $H^2(Y';\Z)$ is its torsion subgroup, so the torsion dichotomy \cite[Theorem~1.1]{CGHHL_JAMS} applies to $\lambda'$ and contradicts $3\le r<\infty$.
\end{proof}


\begin{thebibliography}{99}
\setlength{\itemsep}{0.5pt}

\bibitem{ABW}
P. Albers, B. Bramham and C. Wendl, \emph{On nonseparating contact hypersurfaces in symplectic 4-manifolds}, Algebr. Geom. Topol. \textbf{10} (2010), 697--737.

\bibitem{AFW}
M. Aschenbrenner, S. Friedl and H. Wilton, \emph{3-Manifold Groups}, EMS Series of Lectures in Mathematics, European Mathematical Society Publishing House, Z\"urich, 2015.

\bibitem{Bessieres}
L. Bessi\`eres, G. Besson, M. Boileau, S. Maillot and J. Porti, \emph{Geometrisation of 3-Manifolds}, EMS Tracts in Mathematics, vol.~13, 2010.

\bibitem{BottTu}
R. Bott and L. W. Tu, \emph{Differential Forms in Algebraic Topology}, Graduate Texts in Mathematics, vol.~82, Springer, New York, 1982.

\bibitem{CardonaRechtman}
R. Cardona and A. Rechtman, \emph{Periodic orbits and Birkhoff sections of stable Hamiltonian structures}, J. \'Ec. polytech. Math. \textbf{12} (2025), 235--286.

\bibitem{ChencinerElliptic}
A. Chenciner, \href{https://www.numdam.org/item/SB_1983-1984__26__147_0/}{\emph{La dynamique au voisinage d'un point fixe elliptique conservatif\,: de Poincar\'e et Birkhoff \`a Aubry et Mather}}, S\'eminaire Bourbaki, exp.~622, Ast\'erisque, nos.~121--122 (1985), 147--170.

\bibitem{CDR}
V. Colin, P. Dehornoy and A. Rechtman, \emph{On the existence of supporting broken book decompositions for contact forms in dimension 3}, Invent. Math. \textbf{231} (2023), 1489--1539. 

\bibitem{CG}
D. Cristofaro-Gardiner, O. Edtmair, {\emph{Every Reeb flow on a closed three-manifold has a Birkhoff
section}}, to appear.

\bibitem{CGHHL_two}
D. Cristofaro-Gardiner, U. Hryniewicz, M. Hutchings and H. Liu, \href{https://doi.org/10.2140/gt.2023.27.3801}{\emph{Contact three-manifolds with exactly two simple Reeb orbits}}, Geom. Topol. \textbf{27} (2023), 3801--3831.

\bibitem{CGHHL_JAMS}
D. Cristofaro-Gardiner, U. Hryniewicz, M. Hutchings and H. Liu, \emph{Proof of Hofer--Wysocki--Zehnder's two or infinity conjecture}, J. Amer. Math. Soc. \textbf{39} (2026), no.~4, 915--983. 
\bibitem{CGH_two}
D. Cristofaro-Gardiner and M. Hutchings, \emph{From one Reeb orbit to two}, J. Differential Geom. \textbf{102} (2016), 25--36.

\bibitem{CGHP}
D. Cristofaro-Gardiner, M. Hutchings and D. Pomerleano, \emph{Torsion contact forms in three dimensions have two or infinitely many Reeb orbits}, Geom. Topol. \textbf{23} (2019), 3601--3645.

\bibitem{CGHR}
D. Cristofaro-Gardiner, M. Hutchings and V. G. B. Ramos, \emph{The asymptotics of ECH capacities}, Invent. Math. \textbf{199} (2015), 187--214.

\bibitem{dPP}
\'A. del Pino and F. Presas, \emph{The foliated Weinstein conjecture}, Int. Math. Res. Not. IMRN \textbf{2018}, no.~16, 5148--5177. 

\bibitem{EtnyreGhrist}
J. Etnyre and R. Ghrist, \emph{Tight contact structures via dynamics}, Proc. Amer. Math. Soc. \textbf{127} (1999), 3697--3706.

\bibitem{FassinaPan}
M. Fassina and Y. Pan, \emph{A local obstruction for elliptic operators with real analytic coefficients on flat germs}, Ann. Fac. Sci. Toulouse Math. (6) \textbf{31} (2022), 1343--1363.

\bibitem{Franks}
J. Franks, \emph{Area preserving homeomorphisms of open surfaces of genus zero}, New York J. Math. \textbf{2} (1996), 1--19.

\bibitem{Geiges}
H. Geiges, \emph{Contact geometry}, in Handbook of Differential Geometry, vol.~II, Elsevier, 2006, pp.~315--382.

\bibitem{HasselblattKatok}
B. Hasselblatt and A. Katok, \emph{Principal structures}, in Handbook of Dynamical Systems, vol.~1A, Elsevier, Amsterdam, 2002, pp.~1--203. 

\bibitem{Hatcher3M}
A. Hatcher, \emph{Notes on Basic 3-Manifold Topology}, Cornell notes, revised 2023. 

\bibitem{HatcherAT}
A. Hatcher, \emph{Algebraic Topology}, Cambridge University Press, Cambridge, 2002.

\bibitem{Hofer1993}
H. Hofer, \emph{Pseudoholomorphic curves in symplectizations with applications to the Weinstein conjecture in dimension three}, Invent. Math. \textbf{114} (1993), 515--563.

\bibitem{Hofer1998}
H. Hofer, \href{https://ems.press/content/book-chapter-files/27107}{\emph{Dynamics, topology, and holomorphic curves}}, Doc. Math. Extra Vol. ICM Berlin I (1998), 255--280.

\bibitem{HWZ_convex}
H. Hofer, K. Wysocki and E. Zehnder, \emph{The dynamics on three-dimensional strictly convex energy surfaces}, Ann. of Math. (2) \textbf{148} (1998), 197--289.

\bibitem{HWZ_foliations}
H. Hofer, K. Wysocki and E. Zehnder, \emph{Finite energy foliations of tight three-spheres and Hamiltonian dynamics}, Ann. of Math. (2) \textbf{157} (2003), 125--255.

\bibitem{Hryniewicz}
U. L. Hryniewicz, \emph{A note on Schwartzman--Fried--Sullivan theory, with an application}, J. Fixed Point Theory Appl. \textbf{22} (2020), Paper No. 25.

\bibitem{HutchingsIndex}
M. Hutchings, \emph{The embedded contact homology index revisited}, in New Perspectives and Challenges in Symplectic Field Theory, CRM Proc. Lecture Notes, vol.~49, Amer. Math. Soc., 2009, pp.~263--297.

\bibitem{HutchingsECH}
M. Hutchings, \emph{Lecture notes on embedded contact homology}, Contact and symplectic topology, 389-484,
Bolyai Soc. Math. Stud., 26, Budapest (2014)

\bibitem{HT_stable}
M. Hutchings and C. H. Taubes, \emph{The Weinstein conjecture for stable Hamiltonian structures}, Geom. Topol. \textbf{13} (2009), 901--941.

\bibitem{HT_chord}
M. Hutchings and C. H. Taubes, \emph{Proof of the Arnold chord conjecture in three dimensions, II}, Geom. Topol. \textbf{17} (2013), 2601--2688.

\bibitem{KapovichLeeb}
M. Kapovich and B. Leeb, \href{https://www.math.ucdavis.edu/~kapovich/EPR/KL_1998.pdf}{\emph{3-manifold groups and nonpositive curvature}}, Geom. Funct. Anal. \textbf{8} (1998), 841--852.

\bibitem{Krikorian}
R. Krikorian, \emph{On the divergence of Birkhoff normal forms}, Publ. Math. Inst. Hautes \`Etudes Sci. \textbf{135} (2022), 1--181.

\bibitem{Rabinowitz}
P. H. Rabinowitz, \emph{Periodic solutions of Hamiltonian systems}, Comm. Pure Appl. Math. \textbf{31} (1978), 157--184.

\bibitem{Ramos}
V. G. B. Ramos, \emph{Absolute gradings on ECH and Heegaard Floer homology}, Quantum Topol. \textbf{9} (2018), 207--228.

\bibitem{Scott}
P. Scott, \emph{The geometries of 3-manifolds}, Bull. London Math. Soc. \textbf{15} (1983), 401--487.

\bibitem{Serre}
J.-P. Serre, \emph{Trees}, translated by J. Stillwell, Springer-Verlag, Berlin, 1980.

\bibitem{Sun}
H. Sun, \emph{Virtual domination of 3-manifolds II}, J. London Math. Soc. \textbf{108} (2023), 869--915. 
\bibitem{Taubes}
C. H. Taubes, \emph{The Seiberg--Witten equations and the Weinstein conjecture}, Geom. Topol. \textbf{11} (2007), 2117--2202.

\bibitem{Thurston}
W. P. Thurston, \emph{The Geometry and Topology of Three-Manifolds}, Collected Works, vol.~27.4, American Mathematical Society, Providence, RI, 2022.

\end{thebibliography}
\end{document}